\documentclass[11pt]{amsart}

\usepackage[T1]{fontenc}
\usepackage[utf8]{inputenc}
\usepackage{lmodern}
\usepackage{amsmath,amssymb,amsthm,mathtools}
\usepackage[a4paper,left=2.6cm,right=2.6cm,top=2.6cm,bottom=2.6cm]{geometry}
\usepackage{microtype}
\usepackage{enumitem}
\usepackage{booktabs}
\usepackage{array}
\usepackage{multirow}
\usepackage{xcolor}
\usepackage{tikz}
\usetikzlibrary{decorations.pathreplacing,calc,positioning,arrows.meta}
\usepackage{subcaption}
\usepackage[colorlinks=true,linkcolor=blue!50!black,citecolor=red!50!black,urlcolor=blue!50!black]{hyperref}

\theoremstyle{plain}
\newtheorem{theorem}{Theorem}[section]
\newtheorem{lemma}[theorem]{Lemma}
\newtheorem{proposition}[theorem]{Proposition}
\newtheorem{corollary}[theorem]{Corollary}
\newtheorem{conjecture}[theorem]{Conjecture}
\newtheorem{question}[theorem]{Question}

\theoremstyle{definition}
\newtheorem{definition}[theorem]{Definition}
\newtheorem{example}[theorem]{Example}
\newtheorem{remark}[theorem]{Remark}
\numberwithin{equation}{section}

\makeatletter
\renewcommand{\paragraph}{\@startsection{paragraph}{4}{\z@}%
  {.5\linespacing\@plus.7\linespacing}{-.5em}{\normalfont\itshape}}
\makeatother

\newcommand{\Z}{\mathbb{Z}}
\newcommand{\R}{\mathbb{R}}
\newcommand{\M}{M}                 
\newcommand{\lo}{\ell}             
\newcommand{\I}{I}                 
\newcommand{\arc}[2]{[#1,\,#2)}    
\newcommand{\sgn}{\operatorname{sgn}}
\DeclareMathOperator{\cut}{cut}

\newcommand{\W}[1]{\textup{(W#1)}}
\newcommand{\co}[1]{\overline{#1}}

\definecolor{cA}{HTML}{E69F00}
\definecolor{cB}{HTML}{56B4E9}
\definecolor{cC}{HTML}{CC79A7}
\definecolor{cD}{HTML}{009E73}
\definecolor{cE}{HTML}{F0E442}
\definecolor{partA}{gray}{0.35}
\definecolor{partB}{gray}{0.88}
\colorlet{kolY}{cB!80}        
\colorlet{kolZ}{cA!90}        
\colorlet{kolX}{gray!45}      
\colorlet{kolJ}{cD!85!black}  
\newcommand{\odc}[4]{%
  \draw[line width=3pt,#4] (#2,#1) -- (#3,#1);
  \draw (#2,#1-0.12) -- (#2,#1+0.12) (#3,#1-0.12) -- (#3,#1+0.12);}

\begin{document}

\title{Fair splitting of necklaces with valued beads}

\author{Noga Alon}
\address{Department of Mathematics, Princeton University, Princeton, NJ 08544, USA and Schools of Mathematics and Computer Science, Tel Aviv University, Tel Aviv 69978, Israel}
\email{nalon@math.princeton.edu}
\thanks{The research of Noga Alon was supported in part by NSF grant DMS-2553988 and by AFOSR grant FA9550261B300.}

\author{Zuzanna Grabarz}
\address{Institute of Mathematics, Silesian University of Technology, 44-100 Gliwice, Poland}
\email{zuzanna.grabarz@polsl.pl}

\author{Jarosław Grytczuk}
\address{Faculty of Mathematics and Information Science, Warsaw University of Technology, 00-662 Warsaw, Poland}
\email{jaroslaw.grytczuk@pw.edu.pl}
\thanks{The research of Jarosław Grytczuk was funded by the National Science Centre, Poland (grant number: 2023/51/B/HS4/00829).}

\author{Marta Więcławska}
\address{Faculty of Mathematics and Information Science, Warsaw University of Technology, 00-662 Warsaw, Poland}
\email{marta.wieclawska@gmail.com}

\begin{abstract}
Let $N$ be an open necklace whose beads are coloured with $k$ colours, the number of beads of
each colour being divisible by $t$, and suppose that every bead carries a non-negative value.
We look for a splitting of $N$ among $t$ thieves which is \emph{fair}---every thief gets the same
number of beads of each colour---and which is, in addition, \emph{envy-free up to one bead} (EF1)
with respect to the values. The continuous necklace splitting theorem suggests that
$(t-1)(k+1)$ cuts should suffice, and we show that this number cannot be lowered for any $t$
and $k$.

For two thieves we prove that $k+1$ cuts always suffice. The proof combines the Hobby--Rice
theorem with a short extremal argument, and the splitting it produces is even envy-free up to an
exchange of two beads of the same colour. For a single colour we give an elementary and
constructive proof that $4$ cuts suffice for three thieves. It is based on a discrete intermediate
value property of EF1 intervals, which we prove for arbitrary flipping sequences of bisections.
We also study \emph{universal} splittings,
which work simultaneously for all valuations: flipping sequences need $k+2$ cuts for some
necklaces, while walks in the graph of fair bisections seem to need only $k+1$.
\end{abstract}

\maketitle

\section{Introduction}\label{sec:intro}

\subsection{Necklace splitting}
Two thieves have stolen an open necklace $N=x_1x_2\cdots x_n$ whose beads are coloured with $k$
colours, each colour occurring an even number of times. They want to cut the necklace into
pieces and to share the pieces so that each of them gets exactly half of the beads of every
colour. The celebrated \emph{Necklace Splitting Theorem}, proved by Goldberg and
West~\cite{GW} and by Alon and West~\cite{AW}, asserts that this is always possible with at most
$k$ cuts. Alon~\cite{A} extended it to $t$ thieves: if the number of beads of every colour is
divisible by $t$, then $(t-1)k$ cuts suffice to split the necklace fairly among $t$ thieves.
Both bounds are tight, as shown by necklaces in which the beads of each colour form a single
block.

The proofs are topological. One first proves a continuous version---for two thieves this is the
Hobby--Rice theorem~\cite{HR,Pinkus}, for $t$ thieves its generalization due to
Alon~\cite{A} (see also Stromquist and Woodall~\cite{SW})---stating that any $r$ continuous
measures on an interval can be simultaneously split into $t$ equal parts using $(t-1)r$ cuts,
and then one rounds the cuts to the boundaries between beads. We refer to the book of
Matoušek~\cite{Mat} for the topological background and to~\cite{AGLM,JPZ,AM,Pal,Me,dLZ} for
some of the many variants, extensions and combinatorial proofs. The algorithmic problem of
finding a fair splitting with $k$ cuts is PPA-complete~\cite{FRG}.

\subsection{Valued beads}
Suppose now that, in addition to its colour, every bead $x$ of the necklace has a
\emph{value} $v(x)\ge 0$ (think of beads made of different materials, or of gems of different
quality). In a fair splitting each thief gets the same number of beads of each colour, but the
total values of the shares may be very different. Of course, an exact equality of values cannot
be expected, since beads cannot be divided. A natural relaxation, which became the central
notion in fair division of indivisible goods, is \emph{envy-freeness up to one good}
(EF1)~\cite{LMMS,Budish,CKMPSW}; see the survey~\cite{AABFLMVW}. In our setting it says that if
some thief is richer than another one, then removing a single bead from the share of the richer
thief eliminates the difference.

\begin{definition}\label{def:main}
Let $N$ be a necklace with beads coloured by $k$ colours and let $v$ be a non-negative
valuation of the beads. A \emph{$t$-splitting} of $N$ is a partition of the set of beads into $t$
\emph{bundles} $B_1,\dots,B_t$; the \emph{number of cuts} of the splitting is the number of
indices $i$ such that $x_i$ and $x_{i+1}$ belong to different bundles (this is the least number
of cuts needed to realize the splitting). The splitting is
\begin{itemize}[leftmargin=*]
\item \emph{fair} if every bundle contains the same number of beads of each colour;
\item \emph{EF1} if for all $i,j$ we have $v(B_i)\ge v(B_j)-\M(B_j)$, where $v(B)=\sum_{x\in B}v(x)$
and $\M(B)$ is the largest value of a bead of $B$ ($\M(\emptyset)=0$).
\end{itemize}
For $t=2$ we speak of \emph{bisections}. A fair bisection $(A,B)$ with $v(A)\ge v(B)$ is EF1 if
and only if $v(A)-v(B)\le v(x)$ for some bead $x\in A$.
\end{definition}

Thus the problem has two layers: the colours have to be split \emph{exactly}, while the values
only \emph{up to one bead}. This combination of a cardinality-type constraint with a
contiguity-type constraint (each bundle is a union of few intervals) places our problem between
the classical necklace splitting and the fair division of indivisible items with
constraints~\cite{Suk}, such as connected (path) allocations~\cite{BCFIMPVZ,Igarashi},
consensus halving~\cite{SimmonsSu,GHIMS} and the recent transfer principles from continuous to
discrete fair division~\cite{DI}. Note that all thieves share the same valuation $v$; so EF1 is
here a \emph{consensus} requirement, as in consensus halving.

How many cuts are needed? Imagine the necklace as a continuous object, each bead being an
interval of length one with a constant value density. The $k$ colour measures and the value
measure are $k+1$ continuous measures, so by Alon's theorem $(t-1)(k+1)$ cuts produce $t$
parts which are exactly equal in every colour and in value. This suggests the following
conjecture.

\begin{conjecture}\label{conj:main}
Let $N$ be a necklace with beads coloured by $k$ colours, the number of beads of every colour
being divisible by $t$, and let $v$ be any non-negative valuation of the beads. Then there is a
fair and EF1 $t$-splitting of $N$ with at most $(t-1)(k+1)$ cuts.
\end{conjecture}

If the number of cuts is not restricted, a fair EF1 $t$-splitting always exists, for any numbers
of colours and thieves. So Conjecture~\ref{conj:main} is really a statement about the number of
cuts. The existence is not entirely obvious. If the beads of each colour are dealt out separately
in a round-robin fashion, every bundle gets an EF1 share of each colour, but summing over the
colours gives only envy-freeness up to $k$ beads.

A short argument works as follows. Divide the beads into \emph{rounds}, each consisting of $t$
beads of the same colour, which is possible since the number of beads of every colour is divisible
by $t$. Process the rounds one by one. In each round, give the most valuable bead to a currently
poorest thief, the second most valuable bead to the second poorest thief, and so on. Every thief
gets one bead of the colour of each round, so the final splitting is fair.

We show that EF1 is preserved by every round, starting from the empty bundles. Let the bundles
before a round be EF1 and ordered so that $v(B_1)\le\dots\le v(B_t)$. Let $y_1,\dots,y_t$ be the
beads of the round with $v(y_1)\ge\dots\ge v(y_t)$, and put $B'_i=B_i\cup\{y_i\}$. Since
$\M(B'_j)\ge\max\{\M(B_j),v(y_j)\}$, we have
\[
v(B'_j)-\M(B'_j)\le\min\bigl\{v(B_j),\ v(B_j)-\M(B_j)+v(y_j)\bigr\}.
\]
For $i\ge j$ the first term gives $v(B'_j)-\M(B'_j)\le v(B_j)\le v(B_i)\le v(B'_i)$. For $i<j$ the
second term gives $v(B'_j)-\M(B'_j)\le v(B_1)+v(y_j)\le v(B_i)+v(y_i)=v(B'_i)$, since
$v(B_j)-\M(B_j)\le v(B_1)$ before the round. So the bundles $B'_1,\dots,B'_t$ are EF1.

This argument may produce splittings with up to $n-1$ cuts. For thieves with different additive
valuations, fair EF1 splittings without a bound on the number of cuts also exist, by a theorem of
Biswas and Barman on EF1 allocations under cardinality constraints~\cite{BB}.

\subsection{Results}
Our main result confirms Conjecture~\ref{conj:main} for two thieves, in a strong form
(Section~\ref{sec:two}). For a necklace $N$ and a valuation $v$ let $d(N,v)$ be the largest
difference $v(x)-v(y)$ over pairs of beads $x,y$ of the same colour.

\begin{theorem}\label{thm:two-intro}
Let $N$ be a necklace with $k$ colours, each colour occurring an even number of times, and let
$v\ge0$ be a valuation of its beads. Then there is a fair bisection $(A,B)$ of $N$ with at most
$k+1$ cuts and two beads $x\in A$, $y\in B$ of the same colour such that
\[
0\le v(A)-v(B)\le v(x)-v(y).
\]
In particular the bisection is EF1, and $|v(A)-v(B)|\le d(N,v)$.
\end{theorem}

The inequality says that the richer part stops being richer if we exchange $x$ and $y$: the
bisection is envy-free \emph{up to an exchange of two beads of the same colour}, which is
stronger than EF1. The proof of Theorem~\ref{thm:two-intro} starts from a Hobby--Rice partition
and chooses, among all fair roundings of the beads cut by it, one with the smallest difference of values; a short
exchange argument shows that this rounding has the required property. As a corollary, two thieves
with \emph{different} valuations can also be served with $k+1$ cuts (Corollary~\ref{cor:cutchoose}).

Our next result shows that Conjecture~\ref{conj:main}, if true, is best possible for every
$t$ and $k$ (Section~\ref{sec:prelim}); in particular, the number of cuts in
Theorem~\ref{thm:two-intro} cannot be decreased.

\begin{theorem}\label{thm:lower-intro}
For all $t\ge2$ and $k\ge1$ there is a necklace with $k$ colours and a $0/1$ valuation of its
beads such that every fair and EF1 $t$-splitting has at least $(t-1)(k+1)$ cuts.
\end{theorem}

For more thieves we deal with the case of one colour, where the problem becomes: \emph{cut a
sequence of $tm$ non-negative numbers into blocks of consecutive terms and distribute the blocks
into $t$ sets of exactly $m$ terms each, so that the sums of the sets are EF1}
(Section~\ref{sec:more}).

\begin{theorem}\label{thm:one-intro}
Conjecture~\ref{conj:main} holds for $k=1$ and $t\in\{2,3\}$: a sequence of $tm$ non-negative
numbers can be split into $t$ sets of $m$ terms with EF1 sums using $2(t-1)$ cuts.
\end{theorem}

The proof for $t=3$ is elementary and constructive. Its main tool is a \emph{discrete
Darboux property} (Lemma~\ref{lem:darboux}): in every flipping sequence of bisections---consecutive
bisections differ by exchanging two elements, and every element changes sides exactly once---the
set of common levels $q$ lying in the EF1 intervals of both halves is an interval. Extensions to
four and more thieves are briefly discussed in Section~\ref{sec:concluding}.

In Section~\ref{sec:universal} we look at \emph{universal} splittings. A flipping sequence is a
sequence of fair bisections in which consecutive bisections differ by exchanging two beads of the
same colour and the last bisection is the complement of the first; whatever the valuation, it
contains an EF1 bisection. Let $\cut(N)$ be the least $r$ such that $N$ has a flipping sequence of
bisections with at most $r$ cuts each. It is natural to expect that $\cut(N)\le k+1$ for every
necklace, which would give a valuation-independent proof of Theorem~\ref{thm:two-intro}. We prove
this for \emph{Gauss necklaces}, in which every colour occurs exactly twice
(Theorem~\ref{thm:gauss}), but in general this natural guess turns out to be false: the
two-coloured necklace $a^6b^2a^2$ has $\cut(N)=4$ (Proposition~\ref{prop:counter}), and for every
$k\ge2$ there are $k$-coloured necklaces with $\cut(N)\ge k+2$. Our computations suggest that
$\cut(N)\le k+2$ might always hold (Question~\ref{q:k+2}). If, however, beads may change sides
repeatedly, i.e., if we only ask for a walk from a fair bisection to its complement in the graph of
fair bisections with at most $r$ cuts, then $r=k+1$ sufficed in all our experiments
(Conjecture~\ref{conj:walks}); such a walk already gives an EF1 bisection for every valuation.

Table~\ref{tab:status} summarizes the status of Conjecture~\ref{conj:main}.

\begin{table}[ht]
\centering
\renewcommand{\arraystretch}{1.25}
\small
\begin{tabular}{c|ccc}
\toprule
 & $k=1$ & $k=2$ & $k\ge3$\\
\midrule
$t=2$ & $2$ (Thm.~\ref{thm:two}) & $3$ (Thm.~\ref{thm:two}) & $k+1$ (Thm.~\ref{thm:two})\\
$t=3$ & $4$ (Thm.~\ref{thm:three}) & open (numerically $6$) & open\\
$t=4$ & $6$ (Sec.~\ref{sec:concluding}) & open (numerically $9$) & open\\
$t\ge5$ & open & open & open\\
\bottomrule
\end{tabular}
\medskip
\caption{The number of cuts that suffice for a fair EF1 splitting among $t$ thieves of a
necklace with $k$ colours. All entries are tight by Theorem~\ref{thm:lower}. ``Numerically $r$''
means that $r$ cuts sufficed in all instances tested in Section~\ref{sec:concluding}. The proof for
$t=4$, $k=1$ is only sketched in Section~\ref{sec:concluding} and will appear elsewhere.}
\label{tab:status}
\end{table}

\subsection*{Organization}
Section~\ref{sec:two} is devoted to two thieves. Section~\ref{sec:prelim} contains the basic
lemmas on EF1 intervals and flips, used in the rest of the paper, and the lower bound.
Section~\ref{sec:universal} deals with flipping
sequences and their discrete Darboux property, Gauss necklaces, the counterexamples and walks in
the flip graph. Section~\ref{sec:more} contains the proof for three thieves and one colour,
including the proof of the Darboux property. We conclude with remarks and open problems in
Section~\ref{sec:concluding}.

\section{Two thieves}\label{sec:two}

In this section we prove Theorem~\ref{thm:two-intro}, which we restate for convenience.

\begin{theorem}\label{thm:two}
Let $N=x_1\cdots x_n$ be a necklace with $k$ colours, each occurring an even number of times,
and let $v\ge0$ be a valuation of its beads. Then there is a fair bisection $(A,B)$ of $N$ with
at most $k+1$ cuts and beads $x\in A$, $y\in B$ of the same colour such that
\begin{equation}\label{eq:exchange}
0\le v(A)-v(B)\le v(x)-v(y).
\end{equation}
Consequently $(A,B)$ is EF1, and $|v(A)-v(B)|\le d(N,v)$.
\end{theorem}

The consequences are immediate: \eqref{eq:exchange} gives $v(A)-\M(A)\le v(A)-v(x)\le
v(B)-v(y)\le v(B)$, and $v(B)-\M(B)\le v(B)\le v(A)$, so the bisection is EF1; moreover
$v(x)-v(y)\le d(N,v)$. By Theorem~\ref{thm:lower-intro} the number $k+1$ cannot be decreased.

\subsection{The continuous necklace}
We identify the bead $x_i$ with the interval $J_i=[i-1,i]$, so that $N$ becomes the interval
$[0,n]$. For a colour $c$ let $\mu_c$ be the Lebesgue measure restricted to the union of the
intervals $J_i$ of beads of colour $c$, and let $\mu_0$ be the measure with density $v(x_i)$ on
$J_i$. These are $k+1$ absolutely continuous measures, so we may apply the Hobby--Rice theorem.

\begin{theorem}[Hobby and Rice~\cite{HR}; see also~\cite{Pinkus,AW}]\label{thm:HR}
Let $\mu_1,\dots,\mu_r$ be finite measures on $[0,n]$, absolutely continuous with respect to the
Lebesgue measure. Then there are points $0=q_0\le q_1\le\dots\le q_r\le q_{r+1}=n$ such that the
sets
\[
A=\bigcup_{i\ \mathrm{even}}[q_i,q_{i+1}],\qquad B=\bigcup_{i\ \mathrm{odd}}[q_i,q_{i+1}]
\]
satisfy $\mu_j(A)=\mu_j(B)$ for $j=1,\dots,r$.
\end{theorem}

Fix such a partition $[0,n]=A\cup B$ for the measures $\mu_0,\mu_1,\dots,\mu_k$, with cut points
$q_1,\dots,q_{k+1}$. Every point of $[0,n]$ which is not a cut point belongs to exactly one of
$A$ and $B$. For each bead put
\[
\alpha_i=|A\cap J_i|\in[0,1],
\]
the fraction of the bead $x_i$ that goes to $A$. Writing $a_c$ for the number of beads of colour
$c$, $v_i=v(x_i)$ and $V=\sum_iv_i$, the equalities $\mu_c(A)=\mu_c(B)$ and $\mu_0(A)=\mu_0(B)$
read
\begin{equation}\label{eq:fractional}
\sum_{i:\,x_i\text{ has colour }c}\alpha_i=\frac{a_c}{2}\quad(c=1,\dots,k),\qquad
\sum_{i=1}^n v_i\alpha_i=\frac V2 .
\end{equation}
A bead is \emph{fractional} if $0<\alpha_i<1$, that is, if some cut point lies in the interior of
$J_i$. Every vector $\beta\in\{0,1\}^n$ defines the bisection $A_\beta=\{x_i:\beta_i=1\}$,
$B_\beta=\{x_i:\beta_i=0\}$ of the beads; we call $\beta$ a \emph{rounding} if $\beta_i=\alpha_i$
for every bead $x_i$ which is not fractional.

Rounding a fractional bead $x_i$ means giving the whole interval $J_i$ to one of the parts, and this
can be done by moving cut points. Indeed, a point of $[0,n]$ which is not a cut point belongs to $A$
or to $B$ according to the parity of the number of cut points on its left. So if $x_i$ is to join
the part containing the left end of $J_i$, we slide all cut points lying in the interior of $J_i$ to
its right end, and otherwise to its left end; the parts of the other beads do not change, and cut
points which meet at the same point cancel in pairs. No new cut points are created, hence
\emph{every rounding $\beta$ defines a bisection $(A_\beta,B_\beta)$ with at most as many cuts as
there are cut points}, i.e., at most $k+1$.
This is the standard way of passing from the continuous necklace to the discrete one, as the
following example shows.

\begin{figure}[ht]
\centering
\begin{tikzpicture}[xscale=1.2,yscale=1]
  \def\colors{{"cA","cB","cA","cA","cB","cA"}}
  \newcommand{\beads}[1]{%
    \foreach \i in {0,...,5}{
      \pgfmathsetmacro{\c}{\colors[\i]}
      \filldraw[draw=black!70,fill=\c] (\i,#1) rectangle (\i+1,#1+0.65);
    }
    \fill[partB] (0,#1-0.1) rectangle (6,#1-0.35);
    \draw[black!40] (0,#1-0.1) rectangle (6,#1-0.35);
  }
  \newcommand{\Apart}[3]{\fill[partA] (#2,#1-0.1) rectangle (#3,#1-0.35);}
  \newcommand{\cutat}[2]{\draw[red!70!black,very thick,dashed] (#2,#1+0.8) -- (#2,#1-0.5);}
  \newcommand{\oldcut}[2]{\draw[red!70!black!45,thin,dashed] (#2,#1+0.8) -- (#2,#1-0.5);}
  \newcommand{\slide}[3]{\draw[-{Stealth},red!70!black,thick] (#2,#1+0.85) -- (#3,#1+0.85);}
  \beads{0}
  \Apart{0}{0}{2.3333}\Apart{0}{5.3333}{6}
  \cutat{0}{2.3333}\cutat{0}{5.3333}
  \node[anchor=east] at (-0.2,0.25) {(a)};
  \node[anchor=west,align=left,font=\small] at (6.25,0.25) {$q_1=2\tfrac13,\ q_2=5\tfrac13$\\ $\alpha_3=\tfrac13,\ \alpha_6=\tfrac23$};
  \beads{-1.75}
  \Apart{-1.75}{0}{2}\Apart{-1.75}{5}{6}
  \oldcut{-1.75}{2.3333}\oldcut{-1.75}{5.3333}
  \cutat{-1.75}{2}\cutat{-1.75}{5}
  \slide{-1.75}{2.3333}{2.03}\slide{-1.75}{5.3333}{5.03}
  \node[anchor=east] at (-0.2,-1.5) {(b)};
  \node[anchor=west,align=left,font=\small] at (6.25,-1.5) {$x_6\to A,\ x_3\to B$\\ two cuts};
  \beads{-3.5}
  \Apart{-3.5}{0}{3}
  \oldcut{-3.5}{2.3333}\oldcut{-3.5}{5.3333}
  \cutat{-3.5}{3}
  \slide{-3.5}{2.3333}{2.97}\slide{-3.5}{5.3333}{5.97}
  \node[anchor=east] at (-0.2,-3.25) {(c)};
  \node[anchor=west,align=left,font=\small] at (6.25,-3.25) {$x_3\to A,\ x_6\to B$\\ one cut};
  \foreach \i in {1,...,6} \node[font=\scriptsize,black!60] at (\i-0.5,1.05) {$x_{\i}$};
\end{tikzpicture}
\caption{From the Hobby--Rice theorem to the Necklace Splitting Theorem (Example~\ref{ex:HR-NST}) for
the necklace $abaaba$ (colour $a$ orange, colour $b$ blue); the bar below each row shows the parts
$A$ (dark) and $B$ (light). (a) A partition halving both colours with two cut points; the beads
$x_3$ and $x_6$ are fractional. (b), (c) The two fair roundings, obtained by sliding the cut points
to the ends of the beads; in (c) the second cut point reaches the end of the necklace and
disappears.}
\label{fig:HR-NST}
\end{figure}
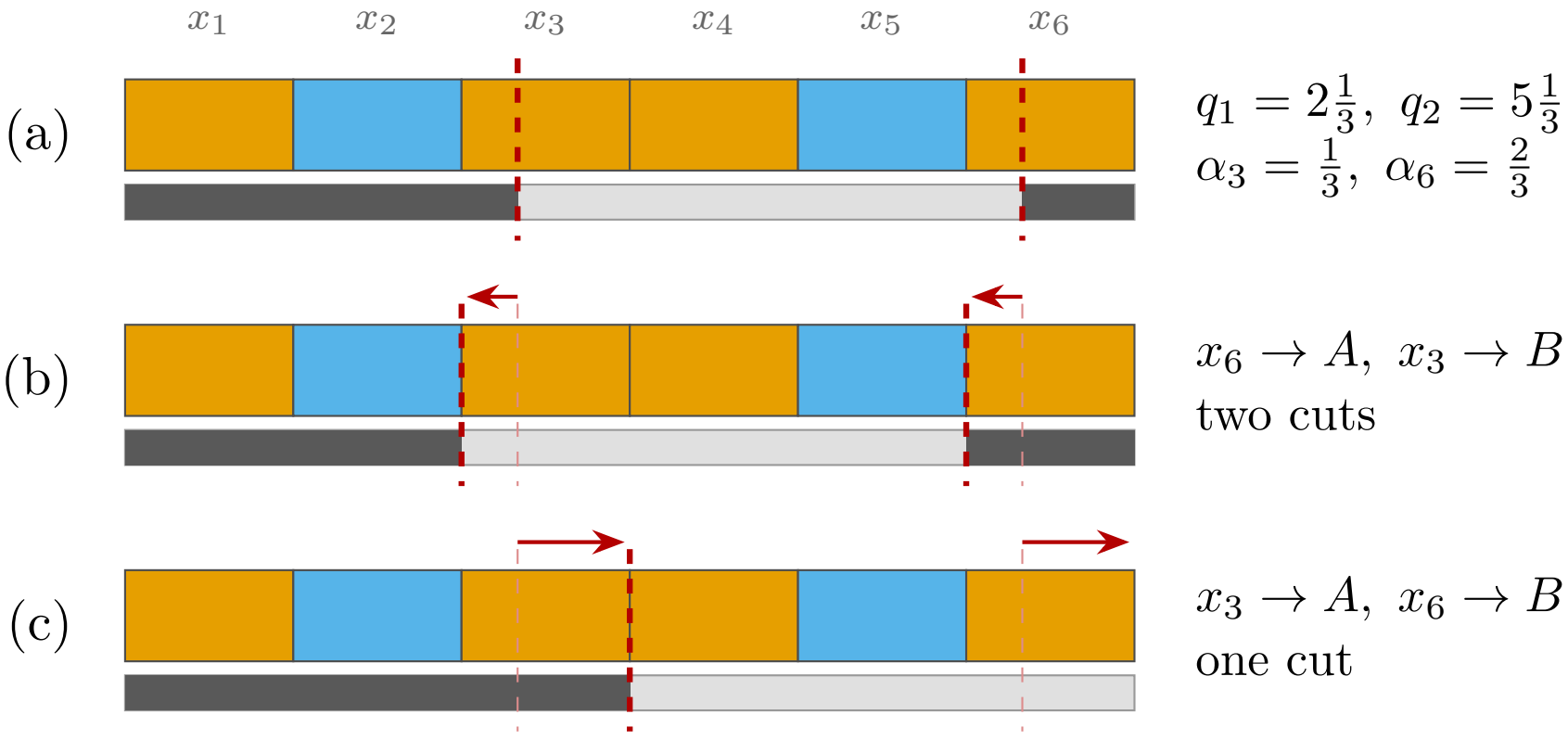

\begin{example}[Hobby--Rice implies the Necklace Splitting Theorem]\label{ex:HR-NST}
Apply Theorem~\ref{thm:HR} only to the $k$ colour measures $\mu_1,\dots,\mu_k$. We obtain $k$ cut
points, and the fractions $\alpha_i$ satisfy the first $k$ equalities in~\eqref{eq:fractional}.
Hence for every colour $c$ the fractions of the fractional beads of colour $c$ add up to an integer
$s_c$, namely $a_c/2$ minus the number of beads of colour $c$ contained in $A$. Putting any $s_c$
of these beads into $A$ and the others into $B$, for every colour $c$, we obtain a rounding whose
bisection is fair, and by the above it has at most $k$ cuts. This is the classical derivation of the
Necklace Splitting Theorem for two thieves from the Hobby--Rice theorem~\cite{AW,Mat}.

For instance, for $N=abaaba$ the cut points $q_1=2\tfrac13$ and $q_2=5\tfrac13$ halve both colours:
$B=[q_1,q_2]$ contains $\tfrac23+1+\tfrac13=2$ beads of colour $a$ and one bead of colour $b$; see
Figure~\ref{fig:HR-NST}. The fractional beads are $x_3$ and $x_6$, with $\alpha_3=\tfrac13$ and
$\alpha_6=\tfrac23$, and $s_a=1$, so exactly one of them goes to $A$. Giving $x_6$ to $A$ (and
$x_3$ to $B$) slides $q_1$ to $2$ and $q_2$ to $5$, and gives the fair bisection
$A=\{x_1,x_2,x_6\}$ with two cuts. Giving $x_3$ to $A$ (and $x_6$ to $B$) slides $q_1$ to $3$ and
$q_2$ to $6$, the end of the necklace, and gives $A=\{x_1,x_2,x_3\}$ with a single cut.
\end{example}

\subsection{\texorpdfstring{Proof of Theorem~\ref{thm:two}}{Proof of Theorem 2.1}}
Let $F$ be the set of indices of fractional beads, and for a colour $c$ let $F_c$ be the set of
$i\in F$ such that $x_i$ has colour $c$. By \eqref{eq:fractional},
\[
s_c=\sum_{i\in F_c}\alpha_i=\frac{a_c}{2}-\bigl|\{i\notin F:\ x_i\text{ has colour }c,\ \alpha_i=1\}\bigr|
\]
is an integer. Call a rounding $\beta$ \emph{fair} if $\sum_{i\in F_c}\beta_i=s_c$ for every
colour $c$. As in Example~\ref{ex:HR-NST}, fair roundings exist (put any $s_c$ of the beads of $F_c$
into $A$), each of them defines a fair bisection $(A_\beta,B_\beta)$, and this bisection has at
most $k+1$ cuts, since it is obtained by moving the $k+1$ cut points. Among all fair roundings
choose one, $\beta$, for which $|v(A_\beta)-v(B_\beta)|$ is as small as possible.

If $v(A_\beta)=v(B_\beta)$, then, exchanging the names of the parts if necessary, we may assume that
a most valuable bead $x$ of colour $1$ lies in $A_\beta$; by fairness $B_\beta$ contains a bead $y$ of
colour $1$, and \eqref{eq:exchange} holds since $v(x)\ge v(y)$. Otherwise, as the Hobby--Rice
partition is symmetric in $A$ and $B$, we may assume that $d=v(A_\beta)-v(B_\beta)>0$. By
\eqref{eq:fractional} the fractional bisection satisfies $\sum_iv_i\alpha_i=V/2$, hence
\[
0<\frac d2=v(A_\beta)-\frac V2=\sum_{i\in F}(\beta_i-\alpha_i)v_i
=\sum_c\ \sum_{i\in F_c}(\beta_i-\alpha_i)v_i ,
\]
while $\sum_{i\in F_c}(\beta_i-\alpha_i)=0$ for every colour $c$: during the rounding, $A$ gains
exactly as much of every colour as it loses. Consequently there is a colour $c$ such that $A$ gains
value on the beads of colour $c$, that is, $\sum_{i\in F_c}(\beta_i-\alpha_i)v_i>0$. Let
$P=\{i\in F_c:\beta_i=1\}$ and $Q=\{i\in F_c:\beta_i=0\}$. Then
$\sum_{i\in P}(1-\alpha_i)=\sum_{j\in Q}\alpha_j$ and
\[
\sum_{i\in P}(1-\alpha_i)v_i>\sum_{j\in Q}\alpha_jv_j .
\]
\emph{The crucial point is that there are two beads $x=x_i$, $i\in P$, and $y=x_j$, $j\in Q$, of
colour $c$ with $v(x)>v(y)$.} Otherwise $\max_{i\in P}v_i\le\min_{j\in Q}v_j$, and then
\[
\sum_{i\in P}(1-\alpha_i)v_i\le\max_{i\in P}v_i\sum_{i\in P}(1-\alpha_i)
=\max_{i\in P}v_i\sum_{j\in Q}\alpha_j\le\sum_{j\in Q}\alpha_jv_j ,
\]
a contradiction. (One must not confuse the measure of colour $c$ gained by $A$, which is zero,
with the value gained by $A$ on the beads of colour $c$, which is positive.)

So $x\in A_\beta$ and $y\in B_\beta$ are fractional beads of the same colour with $v(x)>v(y)$.
Exchanging them gives another fair rounding $\beta'$, whose bisection again has at most $k+1$
cuts, and
\[
v(A_{\beta'})-v(B_{\beta'})=d-2\bigl(v(x)-v(y)\bigr)<d .
\]
By the minimality of $\beta$ we have $|d-2(v(x)-v(y))|\ge d$, which forces
$d-2(v(x)-v(y))\le-d$; after the exchange $B$ becomes at least as much richer than $A$ as $A$ was
before. Hence $0<d\le v(x)-v(y)$, and $(A,B)=(A_\beta,B_\beta)$ satisfies \eqref{eq:exchange}.
\qed

\subsection{An example}

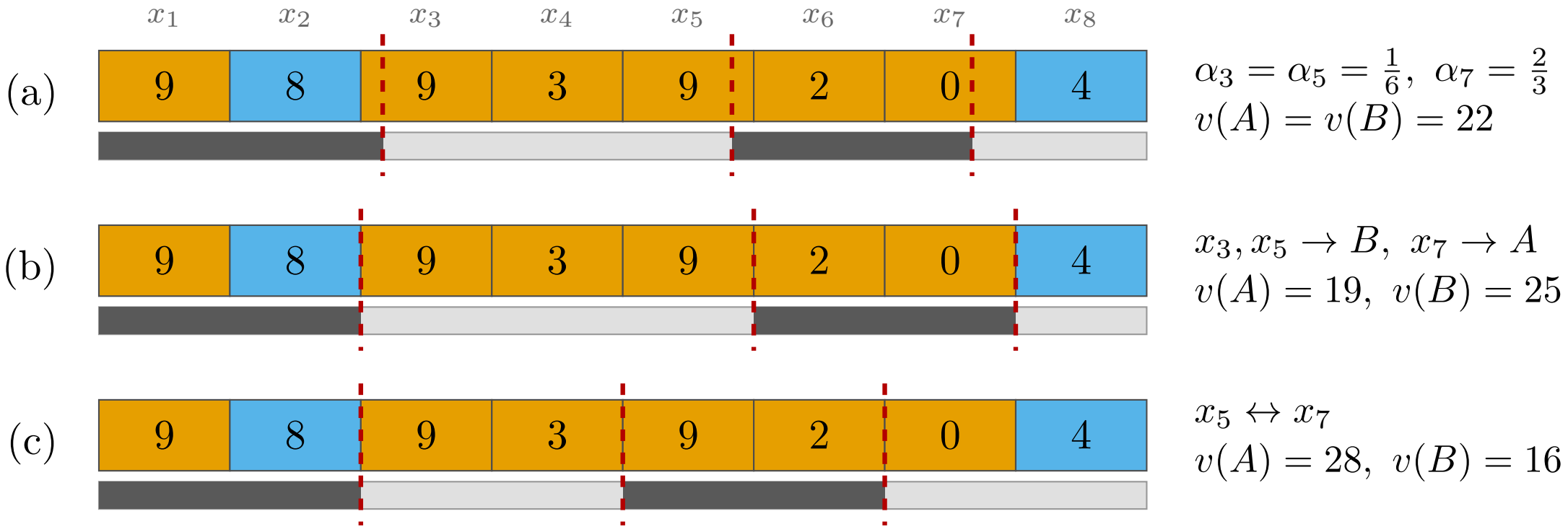
\begin{figure}[ht]
\centering
\begin{tikzpicture}[xscale=1.2,yscale=1]
  \def\colors{{"cA","cB","cA","cA","cA","cA","cA","cB"}}
  \def\vals{{9,8,9,3,9,2,0,4}}
  \newcommand{\beads}[1]{%
    \foreach \i in {0,...,7}{
      \pgfmathsetmacro{\c}{\colors[\i]}
      \pgfmathtruncatemacro{\vv}{\vals[\i]}
      \filldraw[draw=black!70,fill=\c] (\i,#1) rectangle (\i+1,#1+0.65);
      \node at (\i+0.5,#1+0.325) {$\vv$};
    }
    \fill[partB] (0,#1-0.1) rectangle (8,#1-0.35);
    \draw[black!40] (0,#1-0.1) rectangle (8,#1-0.35);
  }
  \newcommand{\Apart}[3]{\fill[partA] (#2,#1-0.1) rectangle (#3,#1-0.35);}
  \newcommand{\cutat}[2]{\draw[red!70!black,very thick,dashed] (#2,#1+0.8) -- (#2,#1-0.5);}
  \beads{0}
  \Apart{0}{0}{2.1667}\Apart{0}{4.8333}{6.6667}
  \cutat{0}{2.1667}\cutat{0}{4.8333}\cutat{0}{6.6667}
  \node[anchor=east] at (-0.2,0.25) {(a)};
  \node[anchor=west,align=left,font=\small] at (8.25,0.25) {$\alpha_3=\alpha_5=\tfrac16,\ \alpha_7=\tfrac23$\\ $v(A)=v(B)=22$};
  \beads{-1.6}
  \Apart{-1.6}{0}{2}\Apart{-1.6}{5}{7}
  \cutat{-1.6}{2}\cutat{-1.6}{5}\cutat{-1.6}{7}
  \node[anchor=east] at (-0.2,-1.35) {(b)};
  \node[anchor=west,align=left,font=\small] at (8.25,-1.35) {$x_3,x_5\to B,\ x_7\to A$\\ $v(A)=19,\ v(B)=25$};
  \beads{-3.2}
  \Apart{-3.2}{0}{2}\Apart{-3.2}{4}{6}
  \cutat{-3.2}{2}\cutat{-3.2}{4}\cutat{-3.2}{6}
  \node[anchor=east] at (-0.2,-2.95) {(c)};
  \node[anchor=west,align=left,font=\small] at (8.25,-2.95) {$x_5\leftrightarrow x_7$\\ $v(A)=28,\ v(B)=16$};
  \foreach \i in {1,...,8} \node[font=\scriptsize,black!60] at (\i-0.5,0.95) {$x_{\i}$};
\end{tikzpicture}
\caption{The proof of Theorem~\ref{thm:two} on the necklace $abaaaaab$ (colour $a$ orange,
colour $b$ blue; the numbers are the values). The bar below each row shows the parts $A$ (dark)
and $B$ (light). (a) A Hobby--Rice partition with three fractional beads. (b) The fair rounding
minimizing $|v(A)-v(B)|$; it is a fair EF1 bisection with $3$ cuts. (c) Exchanging the beads
$x_5\in B$ and $x_7\in A$ of the proof makes the difference larger.}
\label{fig:example}
\end{figure}

\begin{example}\label{ex:two}
Let $N=x_1\cdots x_8$ have colours $a\,b\,a\,a\,a\,a\,a\,b$ and values $9,8,9,3,9,2,0,4$, so that
$V=44$; see Figure~\ref{fig:example}. A Hobby--Rice partition is given by the cut points
$q_1=2\tfrac16$, $q_2=4\tfrac56$, $q_3=6\tfrac23$, with $A=[0,q_1]\cup[q_2,q_3]$. The fractional
beads are $x_3,x_5,x_7$, all of colour $a$, with $\alpha_3=\alpha_5=\tfrac16$ and
$\alpha_7=\tfrac23$; indeed $A$ contains $1+\tfrac16+\tfrac16+1+\tfrac23=3$ beads of colour $a$,
one bead of colour $b$, and value $9+8+\tfrac96+\tfrac96+2=22$. Here $s_a=1$, so a fair rounding
puts exactly one of the beads $x_3,x_5,x_7$ into $A$. The beads $x_1,x_2,x_6$ belong to $A$ in every
rounding and have total value $19$. Putting $x_3$ or $x_5$ into $A$ gives $v(A)=28$ and $v(B)=16$,
while putting $x_7$ into $A$ gives $v(A)=19$ and $v(B)=25$; the last rounding minimizes
$|v(A)-v(B)|$. Now the richer part is $B=\{x_3,x_4,x_5,x_8\}$; in the rounding it gained the value
$\tfrac16\cdot9+\tfrac16\cdot9-\tfrac13\cdot0=3$ on the beads of colour $a$, and the pair of the
proof is $x=x_5\in B$, $y=x_7\in A$ (or $x=x_3$). Exchanging them gives $v(A)=28$ and $v(B)=16$,
which is worse, in accordance with the inequality $0\le v(B)-v(A)=6\le v(x_5)-v(x_7)=9$. One checks
that this necklace has no fair EF1 bisection with fewer than three cuts.
\end{example}

\subsection{Consequences and remarks}

For one colour Theorem~\ref{thm:two} gives the following statement, which also has an elementary
proof by flipping sequences (Corollary~\ref{cor:k1}).

\begin{corollary}
Any sequence of $2m$ non-negative numbers can be cut in at most two places so that the pieces
can be divided into two sets of $m$ terms each with EF1 sums.
\end{corollary}

Theorem~\ref{thm:two} also covers thieves with different valuations, by the classical
cut-and-choose procedure.

\begin{corollary}\label{cor:cutchoose}
Let the first thief have an additive valuation $u\ge0$ of the beads and the second one an
arbitrary monotone valuation $w$ of sets of beads. Then there is a fair bisection with at most
$k+1$ cuts and an assignment of its parts to the thieves such that the first thief is EF1 and
the second one is envy-free.
\end{corollary}

\begin{proof}
Apply Theorem~\ref{thm:two} with $v=u$. The resulting bisection is EF1 with respect to $u$, so
the first thief is EF1 whichever part it receives. Let the second thief choose its preferred
part.
\end{proof}

\begin{remark}[Algorithmic aspects]
Once a Hobby--Rice partition is known, the rest of the proof is a simple local search: starting
from any fair rounding, exchange two fractional beads $x$ in the richer part and $y$ in the poorer
part, of the same colour and with $v(x)>v(y)$, as long as this decreases $|v(A)-v(B)|$. By the
proof above, the procedure stops at a bisection satisfying \eqref{eq:exchange}. The Hobby--Rice
step is the hard one; already finding a fair bisection with $k$ cuts is PPA-complete~\cite{FRG}.
For a fixed number of colours one can of course find a fair EF1 bisection with at most $k+1$ cuts
by checking all $O(n^{k+1})$ candidates. For $k=1$ the flipping argument of
Corollary~\ref{cor:k1} gives a linear-time algorithm.
\end{remark}

\section{EF1 intervals, flips and the lower bound}\label{sec:prelim}

\subsection{EF1 intervals}
Throughout, $v$ is a fixed non-negative valuation of a finite ground set (beads, or indices of a
sequence). For a set $B$ we write $v(B)=\sum_{x\in B}v(x)$, $\M(B)=\max_{x\in B}v(x)$
($\M(\emptyset)=0$), and
\[
\lo(B)=v(B)-\M(B),\qquad \I(B)=[\lo(B),\,v(B)].
\]
So $\lo(B)$ is the value of $B$ after removing its most valuable element; we call $\I(B)$ the
\emph{EF1 interval} of $B$. For $x\notin D$ we write $D+x=D\cup\{x\}$.

\begin{lemma}\phantomsection\label{lem:intervals}
\begin{enumerate}[leftmargin=*,label=\textup{(\alph*)}]
\item Disjoint sets $B_1,\dots,B_t$ are EF1 if and only if
  $\I(B_1)\cap\dots\cap\I(B_t)\neq\emptyset$.
\item If $x\notin D$, then $v(D)\in\I(D+x)$. In particular, if $x,y\notin D$, then
  $v(D)\in\I(D+x)\cap\I(D+y)$: the EF1 intervals of two sets that differ by exchanging one
  element intersect.
\item If $x,y\notin D$ and $v(x)\le v(y)$, then $v(D+x)\le v(D+y)$ and $\lo(D+x)\le\lo(D+y)$.
\end{enumerate}
\end{lemma}

\begin{proof}
(a) The EF1 condition is $\lo(B_j)\le v(B_i)$ for all $i,j$, that is,
$\max_j\lo(B_j)\le\min_i v(B_i)$, and
$\bigcap_i\I(B_i)=[\max_j\lo(B_j),\min_i v(B_i)]$.
(b) $\lo(D+x)=v(D)+v(x)-\M(D+x)\le v(D)\le v(D+x)$, since $\M(D+x)\ge v(x)$.
(c) The first inequality is clear; for the second note that
$\lo(D+x)=v(D)-\max\{\M(D)-v(x),0\}$ is non-decreasing in $v(x)$.
\end{proof}

\begin{figure}[ht]
\centering
\begin{tikzpicture}[x=0.5cm,y=1cm]
  \fill[kolJ!15] (3,0) rectangle (6,1.75);
  \draw[-{Stealth}] (0,0) -- (10.5,0);
  \draw[dashed] (3,0) -- (3,1.75) (6,0) -- (6,1.75);
  \odc{1.45}{1}{6.5}{kolY}
  \odc{1.0}{3}{9}{kolZ}
  \odc{0.55}{2}{6}{kolX}
  \node[left,font=\small] at (0,1.45) {$\I(B_1)$};
  \node[left,font=\small] at (0,1.0) {$\I(B_2)$};
  \node[left,font=\small] at (0,0.55) {$\I(B_3)$};
  \node[below left,font=\scriptsize,inner xsep=0pt] at (3.2,0) {$\max_j\lo(B_j)$};
  \node[below right,font=\scriptsize,inner xsep=0pt] at (5.8,0) {$\min_i v(B_i)$};
  \node at (5.25,-0.8) {(a)};
\end{tikzpicture}\hspace{1.2cm}%
\begin{tikzpicture}[x=0.5cm,y=1cm]
  \draw[-{Stealth}] (0,0) -- (10.5,0);
  \draw[dashed] (4.5,0) -- (4.5,1.75);
  \odc{1.3}{3}{6.5}{kolY}
  \odc{0.7}{4}{7.5}{kolZ}
  \node[left,font=\small] at (0,1.3) {$\I(D+x)$};
  \node[left,font=\small] at (0,0.7) {$\I(D+y)$};
  \node[right,font=\scriptsize] at (6.6,1.3) {$v(D)+v(x)$};
  \node[right,font=\scriptsize] at (7.6,0.7) {$v(D)+v(y)$};
  \node[below,font=\scriptsize] at (4.5,0) {$v(D)$};
  \node at (5.25,-0.8) {(b)};
\end{tikzpicture}
\caption{(a) Three sets are EF1 if and only if their EF1 intervals have a common point; the
common part is $[\max_j\lo(B_j),\min_iv(B_i)]$ (shaded). (b) Lemma~\ref{lem:intervals}(b),(c): the
EF1 intervals of two sets differing by an exchange of one element contain $v(D)$; if
$v(x)\le v(y)$ (as in the picture), both ends of $\I(D+y)$ are not smaller than the corresponding
ends of $\I(D+x)$.}
\label{fig:intervals}
\end{figure}
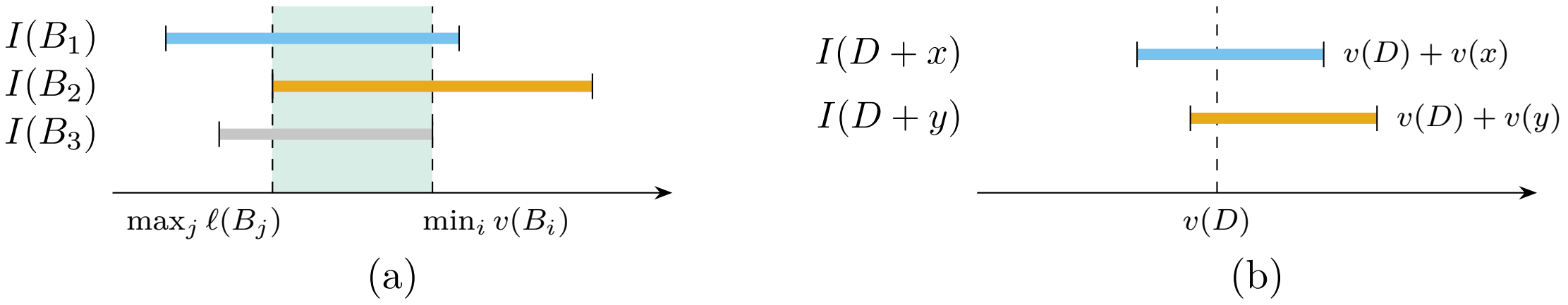

Figure~\ref{fig:intervals} illustrates the lemma.

\subsection{Flips}
Two bisections $X=A\cup B$ and $X=A'\cup B'$ of a set $X$ \emph{differ by a flip} if there are
$a\in A$ and $b\in B$ such that $A'=A-a+b$ and $B'=B-b+a$. If $X$ is the set of beads of a
necklace and $(A,B)$ is fair, then $(A',B')$ is fair if and only if $a$ and $b$ have the same
colour.

\begin{lemma}[Flip Lemma]\label{lem:flip}
Let $(A,B)$ and $(A',B')$ be two bisections of $X$ which differ by a flip, and suppose that
$v(A)\le v(B)$ and $v(A')\ge v(B')$. Then at least one of them is EF1.
\end{lemma}

\begin{proof}
Write $A=P+a$, $B=Q+b$, $A'=P+b$, $B'=Q+a$. Suppose first that $v(P)\le v(Q)$. Then
$\lo(A')\le v(P)\le v(Q)\le v(B')$ by Lemma~\ref{lem:intervals}(b), and $\lo(B')\le v(B')\le
v(A')$; hence $(A',B')$ is EF1. If $v(P)\ge v(Q)$, then symmetrically
$\lo(B)\le v(Q)\le v(P)\le v(A)$ and $\lo(A)\le v(A)\le v(B)$, so $(A,B)$ is EF1.
\end{proof}

\subsection{The lower bound}

\begin{theorem}\label{thm:lower}
Let $t\ge2$ and $k\ge1$. Let $N_{t,k}$ be the necklace consisting of a block of $t$ beads of
colour $c$ for each $c=1,\dots,k-1$, followed by a block of $t^2$ beads of colour $k$, and let $v$
be the valuation which is $1$ on the last $t$ beads and $0$ elsewhere. Then every fair EF1
$t$-splitting of $N_{t,k}$ has at least $(t-1)(k+1)$ cuts.
\end{theorem}

\begin{proof}
Let $(B_1,\dots,B_t)$ be a fair EF1 $t$-splitting and let $c_j$ be the number of beads of value
$1$ in $B_j$. Then $v(B_j)=c_j$ and $\M(B_j)\le1$, so EF1 gives $c_i\ge c_j-1$ for all $i,j$.
Since $\sum_jc_j=t$, this forces $c_j=1$ for every $j$: if some $c_j$ were $0$, all of them would
be at most $1$ and their sum would be smaller than $t$. As $B_j$ contains exactly $t\ge2$ beads of
colour $k$, it contains at least one bead of colour $k$ and value $0$ and one bead of value $1$.
Consider the $k+1$ \emph{segments}: the $k-1$ blocks of colours $1,\dots,k-1$, the block $Z$ of
beads of colour $k$ and value $0$, and the block $U$ of beads of value $1$. By fairness and the
above, every segment meets every bundle. Let a \emph{piece} be a maximal interval of consecutive
beads belonging to one bundle; if the splitting has $r$ cuts, there are $r+1$ pieces. Every segment
meets at least $t$ pieces. No piece meets three segments, because it would then contain the middle
segment, which would meet only one bundle. A piece that meets two segments contains one of the $k$
boundaries between consecutive segments, and each boundary lies in only one piece. Hence
$r+1\ge t(k+1)-k$, that is, $r\ge(t-1)(k+1)$.
\end{proof}

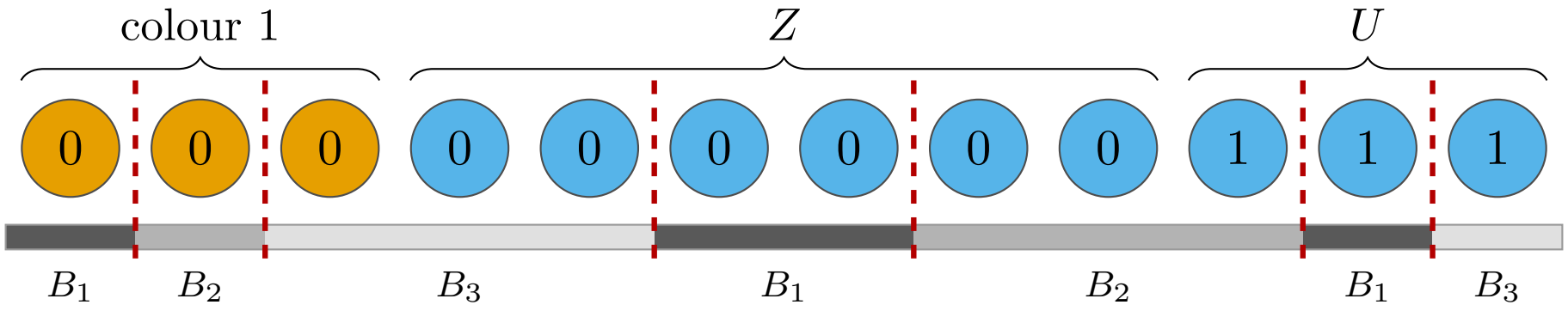
\begin{figure}[ht]
\centering
\begin{tikzpicture}[scale=0.95]
  \def\colors{{"cA","cA","cA","cB","cB","cB","cB","cB","cB","cB","cB","cB"}}
  \def\vals{{0,0,0,0,0,0,0,0,0,1,1,1}}
  \def\parts{{1,2,3,3,3,1,1,2,2,2,1,3}}
  \foreach \i in {0,...,11}{
    \pgfmathsetmacro{\c}{\colors[\i]}
    \pgfmathtruncatemacro{\vv}{\vals[\i]}
    \pgfmathtruncatemacro{\p}{\parts[\i]}
    \node[circle,draw=black!70,fill=\c,minimum size=7.5mm,inner sep=0pt] at (\i*1.05,0) {$\vv$};
    \ifcase\p\or \fill[partA] (\i*1.05-0.525,-0.62) rectangle (\i*1.05+0.525,-0.82);
    \or \fill[gray!60] (\i*1.05-0.525,-0.62) rectangle (\i*1.05+0.525,-0.82);
    \or \fill[partB] (\i*1.05-0.525,-0.62) rectangle (\i*1.05+0.525,-0.82);\fi
  }
  \draw[black!40] (-0.525,-0.62) rectangle (11*1.05+0.525,-0.82);
  \foreach \j in {1,2,5,7,10,11}{
    \draw[red!70!black,very thick,dashed] (\j*1.05-0.525,0.55) -- (\j*1.05-0.525,-0.95);
  }
  \foreach \a/\b/\p in {0/0/1,1/1/2,2/4/3,5/6/1,7/9/2,10/10/1,11/11/3}{
    \node[font=\scriptsize] at ({(\a+\b)*1.05/2},-1.12) {$B_{\p}$};
  }
  \draw[decorate,decoration={brace,amplitude=5pt}] (-0.4,0.55) -- (2.5,0.55) node[midway,above=5pt] {\small colour $1$};
  \draw[decorate,decoration={brace,amplitude=5pt}] (2.75,0.55) -- (8.8,0.55) node[midway,above=5pt] {\small $Z$};
  \draw[decorate,decoration={brace,amplitude=5pt}] (9.05,0.55) -- (11.95,0.55) node[midway,above=5pt] {\small $U$};
\end{tikzpicture}
\caption{The necklace $N_{3,2}$ of Theorem~\ref{thm:lower} (colour $1$ orange, colour $2$ blue;
the numbers are the values) and a fair EF1 splitting among $t=3$ thieves; the bar shows the
bundles $B_1$ (dark), $B_2$ (grey) and $B_3$ (light), each of which gets one bead of colour $1$, three
beads of colour $2$ and value $1$. Each of the $k+1=3$ segments meets all three bundles, hence at
least three pieces, and only the two pieces containing a boundary between segments (the piece
$x_3x_4x_5$ of $B_3$ and the piece $x_8x_9x_{10}$ of $B_2$) are counted twice. Thus there are at least $3\cdot3-2=7$
pieces, i.e., $(t-1)(k+1)=6$ cuts (dashed), and the splitting shown attains this bound.}
\label{fig:lower}
\end{figure}

For $t=2$ and $k=1$ the theorem says that two cuts may be necessary already for the sequence
$0,0,1,1$, and for $k=1$ it shows that the numbers of cuts in Theorem~\ref{thm:one-intro} are
optimal. For $t=2$ it shows that Theorem~\ref{thm:two-intro} is optimal for every $k$.

\begin{remark}\label{rem:efc}
The proof gives more. Call a splitting EF$_c$ if $v(B_i)\ge v(B_j)-\M_c(B_j)$ for all $i,j$, where
$\M_c(B)$ is the sum of the $c$ largest values in $B$. Let $N_{t,k,m}$ be the necklace obtained
from $N_{t,k}$ by replacing the last block by a block of $tm$ beads of colour $k$, the last $m$ of
which have value $1$ (so $N_{t,k}=N_{t,k,t}$). If $m>(t-1)c$, then every fair EF$_c$
$t$-splitting of $N_{t,k,m}$ has at least $(t-1)(k+1)$ cuts. Indeed, the counting above only uses that
every bundle contains a bead of colour $k$ and value $0$ and a bead of value $1$. A bundle without
beads of value $1$ has value $0$, while some other bundle has at least $m/(t-1)>c$ of them; a bundle
without beads of colour $k$ and value $0$ has all its $m$ beads of colour $k$ of value $1$, so the
other bundles have value $0<m-c$. Both contradict EF$_c$. For $c=1$ the assumption $m>t-1$ is just
$m\ge t$, and $m=t$ gives Theorem~\ref{thm:lower}. Thus, for general necklaces, allowing envy up to
any fixed number of beads does not save a single cut.
\end{remark}

\section{Universal splittings: flipping sequences}\label{sec:universal}

The bisection given by Theorem~\ref{thm:two} depends on the valuation. In this section we ask
for a \emph{universal} object: a small family of fair bisections with few cuts which contains
an EF1 bisection for \emph{every} valuation.

\subsection{Flipping sequences}
Let $X$ be a set of $2m$ elements, $(A,B)$ a bisection of $X$, and let
$A=\{a_1,\dots,a_m\}$, $B=\{b_1,\dots,b_m\}$ be enumerations of its parts. For
$i=0,1,\dots,m$ put
\[
A_i=\{b_1,\dots,b_i,a_{i+1},\dots,a_m\},\qquad B_i=\{a_1,\dots,a_i,b_{i+1},\dots,b_m\}.
\]
Then $(A_0,B_0)=(A,B)$, $(A_m,B_m)=(B,A)$, and $(A_{i},B_{i})$ is obtained from
$(A_{i-1},B_{i-1})$ by flipping $a_i$ and $b_i$; every element is flipped exactly once. We call
$(A_i,B_i)_{i=0}^m$ a \emph{flipping sequence} (with respect to the initial bisection and the
matching $a_i\leftrightarrow b_i$). Encoding a bisection of the beads $x_1,\dots,x_{2m}$ by the
word $P=p_1\cdots p_{2m}$ with $p_j=\mathsf A$ if $x_j\in A$ and $p_j=\mathsf B$ otherwise, a
flipping sequence becomes a $(m+1)\times 2m$ \emph{flipping matrix}; the number of cuts of a
bisection is the number of changes of letters in its row.

\begin{lemma}\label{lem:flipseq}
For every non-negative valuation $v$ of $X$, some bisection of a flipping sequence is EF1.
\end{lemma}

\begin{proof}
Let $D_i=v(A_i)-v(B_i)$. Since $D_m=-D_0$, there is an $i<m$ such that $D_i$ and $D_{i+1}$ have
opposite (weak) signs. The bisections $(A_i,B_i)$ and $(A_{i+1},B_{i+1})$ differ by a flip, so
one of them is EF1 by the Flip Lemma~\ref{lem:flip} (after renaming the parts if necessary).
\end{proof}

\begin{corollary}\label{cor:k1}
Let $N=x_1\cdots x_{2m}$ be a necklace whose beads all have the same colour. For every valuation
there is a fair EF1 bisection with at most two cuts, and it can be found in linear time.
\end{corollary}

\begin{proof}
Take $A=\{x_1,\dots,x_m\}$, $B=\{x_{m+1},\dots,x_{2m}\}$ and the matching
$x_i\leftrightarrow x_{m+i}$. Then $A_i=\{x_{i+1},\dots,x_{m+i}\}$ is an interval, so each
bisection of the flipping sequence has at most two cuts; see Figure~\ref{fig:flipmatrix}. By
Lemma~\ref{lem:flipseq} one of them is EF1, and the values $D_i$ can be updated in constant time.
\end{proof}

\begin{figure}[ht]
\centering
\begin{tikzpicture}[scale=0.55]
  \newcommand{\cellA}[2]{\fill[partA] (#2,-#1) rectangle (#2+1,-#1-1); \node[white,font=\small] at (#2+0.5,-#1-0.5) {$\mathsf A$};}
  \newcommand{\cellB}[2]{\fill[partB] (#2,-#1) rectangle (#2+1,-#1-1); \node[font=\small] at (#2+0.5,-#1-0.5) {$\mathsf B$};}
  \cellA00\cellA01\cellA02\cellB03\cellB04\cellB05
  \cellB10\cellA11\cellA12\cellA13\cellB14\cellB15
  \cellB20\cellB21\cellA22\cellA23\cellA24\cellB25
  \cellB30\cellB31\cellB32\cellA33\cellA34\cellA35
  \draw[step=1,black!50] (0,0) grid (6,-4);
  \foreach \c in {1,...,6} \node[font=\small] at (\c-0.5,0.5) {$x_{\c}$};
  \foreach \r in {0,...,3} \node[font=\small,anchor=east] at (-0.2,-\r-0.5) {$P_{\r}$};
\end{tikzpicture}
\caption{The flipping matrix of Corollary~\ref{cor:k1} for $m=3$: every row has at most two
cuts, and the last row is the complement of the first one.}
\label{fig:flipmatrix}
\end{figure}

\subsection{A discrete Darboux property for flipping sequences}\label{sec:twosets}
\begin{figure}[ht]
\centering
\begin{tikzpicture}[x=0.62cm,y=0.5cm]
  \foreach \p in {1,...,5}{
    \node[font=\scriptsize] at (\p-0.5,1.5) {$a_{\p}$};
    \node[font=\scriptsize] at (\p+5.5,1.5) {$b_{\p}$};
  }
  \foreach \i in {0,...,5}{
    \node[font=\scriptsize,anchor=east] at (-0.15,0.5-\i) {$i=\i$};
    \foreach \p in {1,...,5}{
      \ifnum\i<\p\relax
        \filldraw[fill=kolY,draw=white,line width=0.8pt] (\p-1,-\i) rectangle ++(1,1);
        \filldraw[fill=kolZ,draw=white,line width=0.8pt] (\p+5,-\i) rectangle ++(1,1);
      \else
        \filldraw[fill=kolZ,draw=white,line width=0.8pt] (\p-1,-\i) rectangle ++(1,1);
        \filldraw[fill=kolY,draw=white,line width=0.8pt] (\p+5,-\i) rectangle ++(1,1);
      \fi
    }
  }
  \foreach \i in {1,...,5}{
    \draw[thick] (\i-1,-\i) rectangle ++(1,1);
    \draw[thick] (\i+5,-\i) rectangle ++(1,1);
  }
  \foreach \i in {0,...,4} \node[font=\scriptsize,anchor=west] at (11.2,0.5-\i) {$(A_{\i},B_{\i})$};
  \node[font=\scriptsize,anchor=west] at (11.2,-4.5) {$(A_5,B_5)=(B_0,A_0)$};
  \filldraw[fill=kolY,draw=white] (0,-6.3) rectangle ++(0.6,0.6);
  \node[font=\scriptsize,anchor=west] at (0.75,-6) {element of $A_i$};
  \filldraw[fill=kolZ,draw=white] (5.6,-6.3) rectangle ++(0.6,0.6);
  \node[font=\scriptsize,anchor=west] at (6.35,-6) {element of $B_i$};
\end{tikzpicture}
\caption{A flipping sequence with $\mu=5$. Row $i$ shows the bisection $(A_i,B_i)$; passing from
row $i-1$ to row $i$, the elements $a_i$ and $b_i$ (framed) change sides. Every element changes
sides exactly once, so the last row is the complement of the first one.}
\label{fig:staircase}
\end{figure}
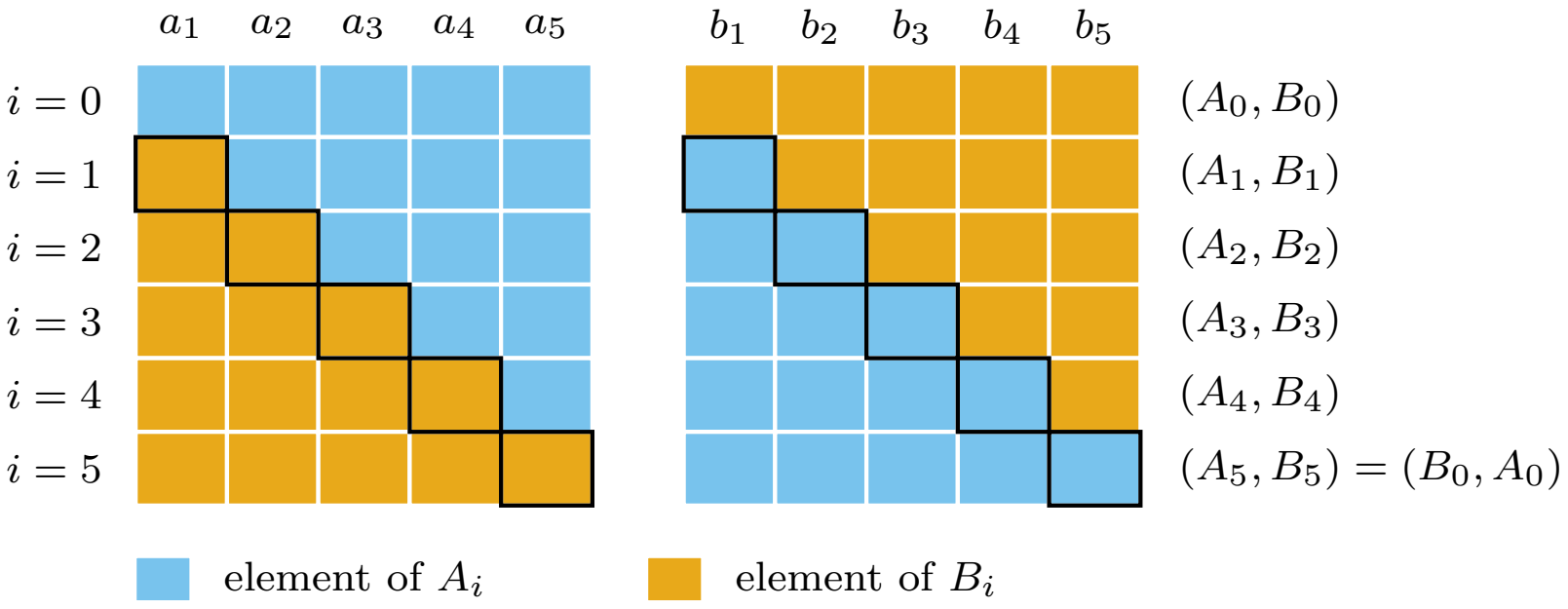

Let $X$ be a finite set of $2\mu$ elements carrying non-negative values, and let
$(A_i,B_i)_{i=0}^{\mu}$ be a flipping sequence of $X$: $X$ is partitioned into pairs $(a_1,b_1),\dots,(a_\mu,b_\mu)$, $A_i=\{b_1,\dots,b_i,a_{i+1},\dots,a_\mu\}$ and
$B_i=X\setminus A_i$. Thus
\begin{equation}\label{eq:step}
A_i=(A_{i-1}\setminus\{a_i\})+b_i,\qquad B_i=(B_{i-1}\setminus\{b_i\})+a_i ,
\end{equation}
every element changes sides exactly once, and $(A_\mu,B_\mu)=(B_0,A_0)$ (Figure~\ref{fig:staircase}).

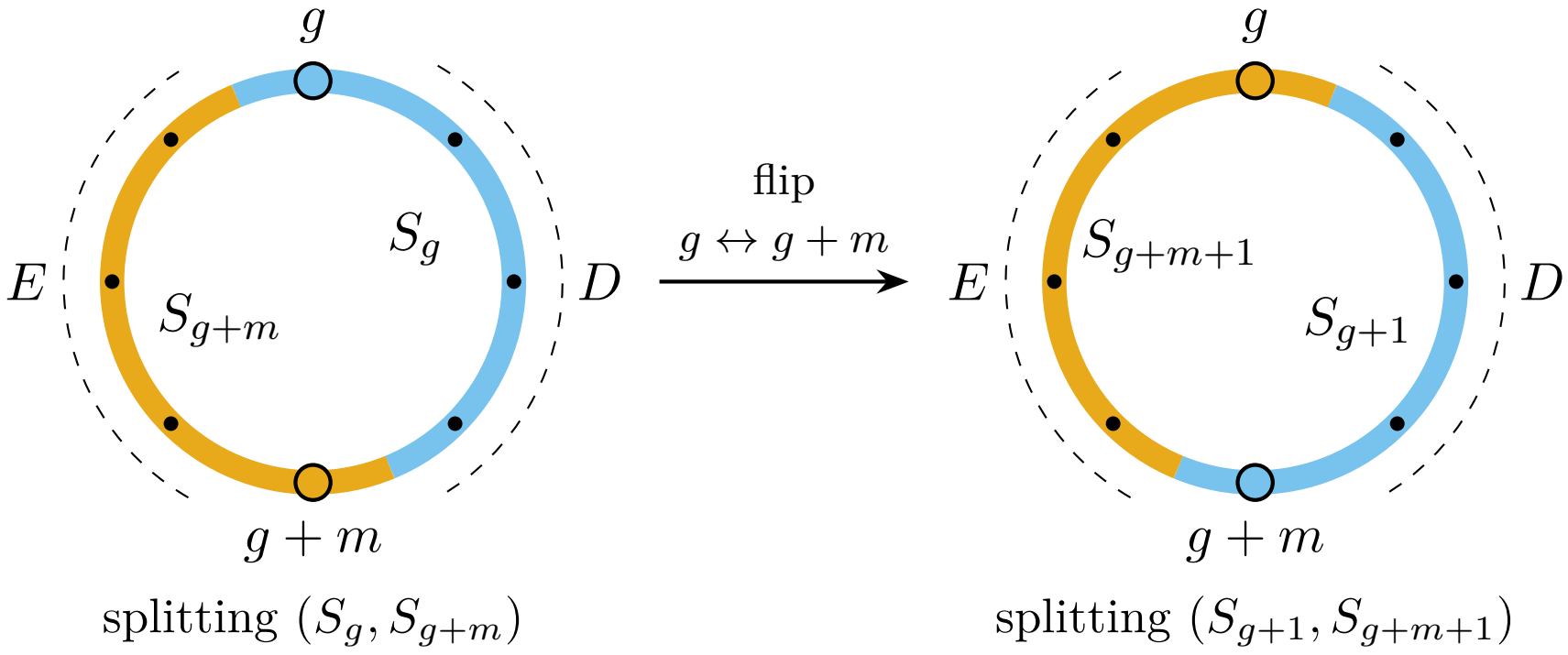
\begin{figure}[ht]
\centering
\begin{tikzpicture}
  \def\R{1.45}
  \draw[line width=5pt,kolY] (112.5:\R) arc[start angle=112.5,end angle=-67.5,radius=\R];
  \draw[line width=5pt,kolZ] (-67.5:\R) arc[start angle=-67.5,end angle=-247.5,radius=\R];
  \foreach \i in {0,...,7} \fill (90-45*\i:\R) circle (1.5pt);
  \filldraw[fill=kolY,thick] (90:\R) circle (3.6pt);
  \filldraw[fill=kolZ,thick] (-90:\R) circle (3.6pt);
  \node[above=4pt] at (90:\R) {$g$};
  \node[below=4pt] at (-90:\R) {$g+m$};
  \node at (22.5:\R-0.65) {$S_g$};
  \node at (202.5:\R-0.72) {$S_{g+m}$};
  \draw[dashed] (60:\R+0.35) arc[start angle=60,end angle=-60,radius=\R+0.35];
  \draw[dashed] (-120:\R+0.35) arc[start angle=-120,end angle=-240,radius=\R+0.35];
  \node at (0:\R+0.62) {$D$};
  \node at (180:\R+0.62) {$E$};
  \node[font=\small] at (0,-\R-1.0) {splitting $(S_g,S_{g+m})$};
  \draw[-{Stealth},thick] (2.5,0) -- (4.3,0);
  \node[font=\footnotesize,align=center] at (3.4,0.5) {flip\\$g\leftrightarrow g+m$};
  \begin{scope}[xshift=6.8cm]
  \draw[line width=5pt,kolY] (67.5:\R) arc[start angle=67.5,end angle=-112.5,radius=\R];
  \draw[line width=5pt,kolZ] (-112.5:\R) arc[start angle=-112.5,end angle=-292.5,radius=\R];
  \foreach \i in {0,...,7} \fill (90-45*\i:\R) circle (1.5pt);
  \filldraw[fill=kolZ,thick] (90:\R) circle (3.6pt);
  \filldraw[fill=kolY,thick] (-90:\R) circle (3.6pt);
  \node[above=4pt] at (90:\R) {$g$};
  \node[below=4pt] at (-90:\R) {$g+m$};
  \node at (-22.5:\R-0.65) {$S_{g+1}$};
  \node at (157.5:\R-0.78) {$S_{g+m+1}$};
  \draw[dashed] (60:\R+0.35) arc[start angle=60,end angle=-60,radius=\R+0.35];
  \draw[dashed] (-120:\R+0.35) arc[start angle=-120,end angle=-240,radius=\R+0.35];
  \node at (0:\R+0.62) {$D$};
  \node at (180:\R+0.62) {$E$};
  \node[font=\small] at (0,-\R-1.0) {splitting $(S_{g+1},S_{g+m+1})$};
  \end{scope}
\end{tikzpicture}
\caption{Half-arcs as a flipping sequence (Example~\ref{ex:windows}, $m=4$). Passing from $S_g$ to
$S_{g+1}$, the halves exchange the elements $g$ and $g+m$ (marked), while
$D=S_g\setminus\{g\}$ and $E=S_{g+m}\setminus\{g+m\}$ stay in place. In the notation of
\eqref{eq:step} this is step $i=g+1$ with $a_i=g$, $b_i=g+m$, $D=D_i$ and $E=E_i$.}
\label{fig:halfarcs}
\end{figure}

\begin{example}[Windows and half-arcs]\label{ex:windows}
Let $P=\{t,t+1,\dots,t+2m-1\}$ be a set of $2m$ consecutive indices and $W_g=\{t+g,\dots,t+g+m-1\}$
for $0\le g\le m$. The bisections $(W_g,P\setminus W_g)$, $g=0,\dots,m$, form a flipping sequence
with pairs $(a_g,b_g)=(t+g-1,\,t+g-1+m)$: passing from $W_{g-1}$ to $W_g$, the window loses its
first element and gains the element following it (this is the sequence of Corollary~\ref{cor:k1}).
Gluing $P$ into a circle $\Z_{2m}$ (with $t=0$), the windows become the \emph{half-arcs}
$S_g=\{g,g+1,\dots,g+m-1\}$, and $P\setminus W_g=S_{g+m}$ (Figure~\ref{fig:halfarcs}). Since
$(S_g,S_{g+m})$ and $(S_{g+m},S_g)$ differ only by the order of the halves, the sequence
$S_0,\dots,S_m$ contains all splittings of the circle $\Z_{2m}$ into two complementary half-arcs.
\end{example}

For a flipping sequence let
\[
\alpha_i=\max\{\lo(A_i),\lo(B_i)\},\qquad \omega_i=\min\{v(A_i),v(B_i)\},\qquad
L=\min_i\alpha_i,\qquad H=\max_i\omega_i .
\]
Note that $\alpha_i\le q\le\omega_i$ if and only if $q\in\I(A_i)\cap\I(B_i)$.

\begin{lemma}[Discrete Darboux property]\label{lem:darboux}
For every flipping sequence and every non-negative valuation:
\begin{enumerate}[leftmargin=*,label=\textup{(\alph*)}]
\item there is $i$ with $\alpha_i\le\omega_i$; in particular $L\le H$;
\item for every $q\in[L,H]$ there is $i$ with $\alpha_i\le q\le\omega_i$, that is,
  $q\in\I(A_i)\cap\I(B_i)$.
\end{enumerate}
\end{lemma}

Part (a) is just Lemma~\ref{lem:flipseq}; part (b) is much stronger: every level between $L$ and
$H$ is attained. Lemma~\ref{lem:darboux}(b) is the main tool for
three thieves (Section~\ref{sec:more}); its proof, the most technical part of the paper,
is given in Section~\ref{sec:darboux}.

\begin{remark}\label{rem:once}
The assumption that every element changes sides exactly once is essential for part (b), although
part (a) holds for any walk of bisections from $(A,B)$ to $(B,A)$ (compare
Proposition~\ref{prop:walks}). Let $X=\{0,\dots,7\}$ with values $(0,1,3,10,3,1,10,30)$, and
consider the bisections whose first halves are
\[
\{0,4,5,6\},\ \{4,5,6,7\},\ \{3,4,6,7\},\ \{2,3,4,6\},\ \{2,4,6,7\},\ \{2,3,4,7\},\ \{1,2,3,7\}.
\]
Consecutive bisections differ by a flip and the last one is the complement of the first one, but
the elements $3$ and $7$ change sides several times. The sets of common levels are $\{14\}$,
$\{14\}$, $\emptyset$, $[16,26]$, $\emptyset$, $\emptyset$, $\{14\}$; thus $L=14$ and $H=26$, but the
level $q=15$ is not attained.
\end{remark}

\subsection{\texorpdfstring{Universal splittings and the parameter $\cut(N)$}{Universal splittings and the parameter cut(N)}}
Now let $N$ be a necklace with $k$ colours, each occurring an even number of times, and let $X$ be
its set of beads. All bisections of a flipping sequence starting from a fair bisection are fair
if and only if every matched pair $a_i,b_i$ consists of two beads of the same colour. Let
$\cut(N)$ be the least $r$ such that $N$ admits a flipping sequence of \emph{fair} bisections
each of which has at most $r$ cuts. By Lemma~\ref{lem:flipseq}, such a sequence is
\emph{universal}: it contains a fair EF1 bisection with at most $r$ cuts for every valuation of
the beads. Let $f(N)\le k$ denote the least number of cuts of a fair bisection of $N$; clearly
$\cut(N)\ge f(N)$, and $\cut(N)=2$ for one colour and $m\ge2$, by Corollary~\ref{cor:k1}.

It is natural to expect that $\cut(N)\le k+1$, or even $\cut(N)\le f(N)+2$, for every necklace
$N$. Either inequality would give a proof of Theorem~\ref{thm:two} independent of the valuation.
We shall see that the first one holds for Gauss necklaces, but both turn out to be false in
general.

\subsection{Bracelets}
The flipping sequences have a convenient description by \emph{bracelets}, that is, cyclic
arrangements of the beads. For $r\ge0$ let $\mathcal F_{N,r}$ be the family of all sets of beads
that form a part of some fair bisection of $N$ with at most $r$ cuts.

\begin{proposition}\label{prop:bracelet}
$\cut(N)\le r$ if and only if the beads of $N$ can be arranged in a bracelet $z_1z_2\cdots z_{2m}$
(indices modulo $2m$) such that every circular interval $\{z_{j+1},\dots,z_{j+m}\}$ belongs to
$\mathcal F_{N,r}$.
\end{proposition}

\begin{proof}
Given a flipping sequence of fair bisections with at most $r$ cuts, consider the bracelet
$a_1\cdots a_m b_1\cdots b_m$. Its circular intervals of length $m$ are exactly the sets $A_i$
and $B_i$, $0\le i\le m$. Conversely, given such a
bracelet put $a_i=z_i$ and $b_i=z_{m+i}$; the sets $A_i$, $B_i$ are again the circular intervals
of length $m$, so all bisections $(A_i,B_i)$ are fair with at most $r$ cuts, and they form a
flipping sequence.
\end{proof}

\subsection{Gauss necklaces}
A necklace is a \emph{Gauss necklace} if each colour occurs exactly twice; such necklaces
correspond to double occurrence words, which also appear in the binary paint shop
problem~\cite{EHO,MS}.

\begin{theorem}\label{thm:gauss}
Every Gauss necklace $N$ with $k$ colours satisfies $\cut(N)\le k+1$.
\end{theorem}

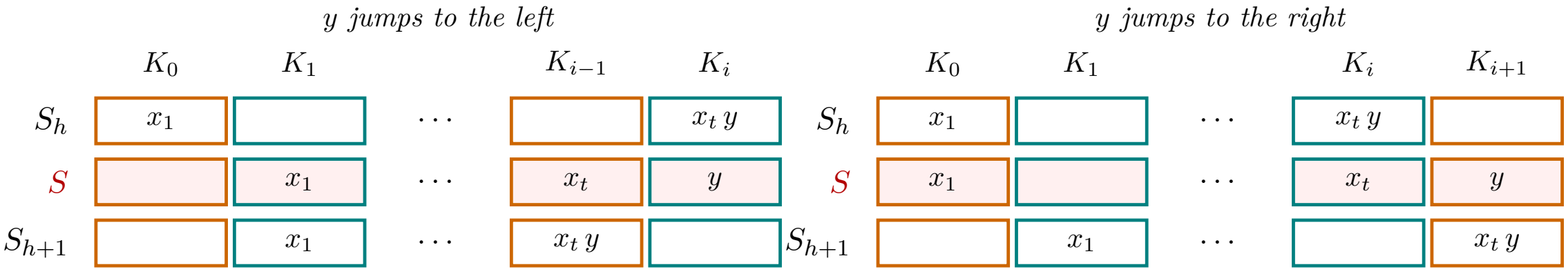
\begin{figure}[ht]
\centering
\begin{tikzpicture}[scale=0.78, every node/.style={transform shape}]
\begin{scope}[xshift=0.00cm]
\node[font=\small\itshape] at (4.25,1.25) {$y$ jumps to the left};
\node[font=\small] at (0.85,0.7) {$K_0$};
\node[font=\small] at (2.55,0.7) {$K_1$};
\node[font=\small] at (5.95,0.7) {$K_{i-1}$};
\node[font=\small] at (7.65,0.7) {$K_i$};
\node[anchor=east] at (-0.15,0.00) {$S_h$};
\draw[orange!80!black,line width=0.9pt] (0.05,-0.28) rectangle (1.65,0.28);
\node[font=\small] at (0.85,0.00) {$x_1$};
\draw[teal,line width=0.9pt] (1.75,-0.28) rectangle (3.35,0.28);
\node at (4.25,0.00) {$\cdots$};
\draw[orange!80!black,line width=0.9pt] (5.15,-0.28) rectangle (6.75,0.28);
\draw[teal,line width=0.9pt] (6.85,-0.28) rectangle (8.45,0.28);
\node[font=\small] at (7.65,0.00) {$x_t\,y$};
\node[anchor=east] at (-0.15,-0.75) {\textcolor{red!70!black}{$S$}};
\draw[orange!80!black,line width=0.9pt,fill=red!6] (0.05,-1.03) rectangle (1.65,-0.47);
\draw[teal,line width=0.9pt,fill=red!6] (1.75,-1.03) rectangle (3.35,-0.47);
\node[font=\small] at (2.55,-0.75) {$x_1$};
\node at (4.25,-0.75) {$\cdots$};
\draw[orange!80!black,line width=0.9pt,fill=red!6] (5.15,-1.03) rectangle (6.75,-0.47);
\node[font=\small] at (5.95,-0.75) {$x_t$};
\draw[teal,line width=0.9pt,fill=red!6] (6.85,-1.03) rectangle (8.45,-0.47);
\node[font=\small] at (7.65,-0.75) {$y$};
\node[anchor=east] at (-0.15,-1.50) {$S_{h+1}$};
\draw[orange!80!black,line width=0.9pt] (0.05,-1.78) rectangle (1.65,-1.22);
\draw[teal,line width=0.9pt] (1.75,-1.78) rectangle (3.35,-1.22);
\node[font=\small] at (2.55,-1.50) {$x_1$};
\node at (4.25,-1.50) {$\cdots$};
\draw[orange!80!black,line width=0.9pt] (5.15,-1.78) rectangle (6.75,-1.22);
\node[font=\small] at (5.95,-1.50) {$x_t\,y$};
\draw[teal,line width=0.9pt] (6.85,-1.78) rectangle (8.45,-1.22);
\end{scope}
\begin{scope}[xshift=9.60cm]
\node[font=\small\itshape] at (4.25,1.25) {$y$ jumps to the right};
\node[font=\small] at (0.85,0.7) {$K_0$};
\node[font=\small] at (2.55,0.7) {$K_1$};
\node[font=\small] at (5.95,0.7) {$K_i$};
\node[font=\small] at (7.65,0.7) {$K_{i+1}$};
\node[anchor=east] at (-0.15,0.00) {$S_h$};
\draw[orange!80!black,line width=0.9pt] (0.05,-0.28) rectangle (1.65,0.28);
\node[font=\small] at (0.85,0.00) {$x_1$};
\draw[teal,line width=0.9pt] (1.75,-0.28) rectangle (3.35,0.28);
\node at (4.25,0.00) {$\cdots$};
\draw[teal,line width=0.9pt] (5.15,-0.28) rectangle (6.75,0.28);
\node[font=\small] at (5.95,0.00) {$x_t\,y$};
\draw[orange!80!black,line width=0.9pt] (6.85,-0.28) rectangle (8.45,0.28);
\node[anchor=east] at (-0.15,-0.75) {\textcolor{red!70!black}{$S$}};
\draw[orange!80!black,line width=0.9pt,fill=red!6] (0.05,-1.03) rectangle (1.65,-0.47);
\node[font=\small] at (0.85,-0.75) {$x_1$};
\draw[teal,line width=0.9pt,fill=red!6] (1.75,-1.03) rectangle (3.35,-0.47);
\node at (4.25,-0.75) {$\cdots$};
\draw[teal,line width=0.9pt,fill=red!6] (5.15,-1.03) rectangle (6.75,-0.47);
\node[font=\small] at (5.95,-0.75) {$x_t$};
\draw[orange!80!black,line width=0.9pt,fill=red!6] (6.85,-1.03) rectangle (8.45,-0.47);
\node[font=\small] at (7.65,-0.75) {$y$};
\node[anchor=east] at (-0.15,-1.50) {$S_{h+1}$};
\draw[orange!80!black,line width=0.9pt] (0.05,-1.78) rectangle (1.65,-1.22);
\draw[teal,line width=0.9pt] (1.75,-1.78) rectangle (3.35,-1.22);
\node[font=\small] at (2.55,-1.50) {$x_1$};
\node at (4.25,-1.50) {$\cdots$};
\draw[teal,line width=0.9pt] (5.15,-1.78) rectangle (6.75,-1.22);
\draw[orange!80!black,line width=0.9pt] (6.85,-1.78) rectangle (8.45,-1.22);
\node[font=\small] at (7.65,-1.50) {$x_t\,y$};
\end{scope}
\end{tikzpicture}
\caption{The inserted arrangement $S$ (red) in the proof of Theorem~\ref{thm:gauss}. Boxes of
even parity are orange, boxes of odd parity are teal; the partner $z$ of $y$ is not shown.}
\label{fig:gauss-step}
\end{figure}

\begin{proof}
Consider $k+2$ boxes $K_0,K_1,\dots,K_{k+1}$ in a row; the \emph{parity} of $K_j$ is the
parity of $j$. An \emph{arrangement} of $N=x_1\cdots x_{2k}$ is an order-preserving placement of
the beads into the boxes, that is, a non-decreasing map $\rho$ from $\{x_1,\dots,x_{2k}\}$ to
$\{0,\dots,k+1\}$. It determines the bisection in which $A$ consists of the beads in even boxes
and $B$ of the beads in odd boxes. Since $\rho$ is non-decreasing and takes at most $k+2$
values, this bisection has at most $k+1$ cuts.

We show by induction on $k$ that there is a sequence of arrangements $R_0,R_1,\dots,R_k$ of $N$
with the following properties:
\begin{enumerate}[leftmargin=*,label=\textup{(G\arabic*)}]
\item\label{G1} in every $R_i$ the two beads of each colour lie in boxes of different parity;
\item\label{G2} $R_{i}$ is obtained from $R_{i-1}$ by moving the two beads of one colour, each to
  an adjacent box;
\item\label{G3} the beads of every colour are moved exactly once.
\end{enumerate}
This proves the theorem: by \ref{G1} all bisections are fair, by \ref{G2} consecutive ones differ
by a flip of two beads of the same colour, and by \ref{G3} each bead changes the parity of its
box exactly once, so the last bisection is the complement of the first one.

For $k=1$ take $\rho_0=(0,1)$ and $\rho_1=(1,2)$. Let $k\ge2$, let $x_t$ be the bead of the same
colour as $x_1$, and let $N'$ be the Gauss necklace with $k-1$ colours obtained by deleting $x_1$
and $x_t$. By induction there is a sequence $R'_0,\dots,R'_{k-1}$ of arrangements of $N'$ with
\ref{G1}--\ref{G3}, which we place in the boxes $K_1,\dots,K_{k+1}$.

Assume first that $t\le 2k-1$, and let $y=x_{t+1}$ be the right neighbour of $x_t$ in $N$. We
extend each $R'_i$ to an arrangement $S_i$ of $N$ by putting $x_t$ into the box of $y$, and $x_1$
into $K_0$ or $K_1$, whichever has parity different from the box of $x_t$. Each $S_i$ is
order-preserving and satisfies \ref{G1}. The sequence $S_0,\dots,S_{k-1}$ also satisfies
\ref{G2}, with one exception: at the unique step $h$ at which the colour of $y$ is moved in
$R'_h\to R'_{h+1}$, the bead $x_t$ moves together with $y$, and $x_1$ changes its box as well.
Let $y$ move from $K_i$ to $K_{i\pm1}$, and let $z$ be the bead of the same colour as $y$. We
insert a new arrangement $S$ between $S_h$ and $S_{h+1}$ (see Figure~\ref{fig:gauss-step}):
\begin{itemize}[leftmargin=*]
\item if $y$ jumps to the left, $S$ is obtained from $S_h$ by moving $x_t$ to $K_{i-1}$ and $x_1$
  to the other box among $K_0,K_1$;
\item if $y$ jumps to the right, $S$ is obtained from $S_h$ by moving $y$ to $K_{i+1}$ and $z$ as
  in $R'_{h+1}$.
\end{itemize}
In both cases $S_h\to S\to S_{h+1}$ are two steps as in \ref{G2}, and $S$ satisfies \ref{G1}. It
remains to check that $S$ is order-preserving. In the first case we need that the bead $x_{t-1}$
(if $t>2$) lies in a box $K_j$ with $j\le i-1$ in $S_h$. Indeed, in $R'_{h+1}$ the bead $x_{t-1}$
precedes $y\in K_{i-1}$; if $x_{t-1}$ does not move at step $h$, it is in the same box in $R'_h$;
if it moves, then $x_{t-1}=z$, and in $R'_h$ it lies in a box $K_j$ with $j\le i$ of parity
different from that of $K_i$, so $j\le i-1$. In the second case we need that $x_{t-1}$ is in a box
$K_j$ with $j\le i$ in $S$; this is clear if $x_{t-1}\ne z$, and if $x_{t-1}=z$, then in
$R'_{h+1}$ it lies in a box $K_j$ with $j\le i+1$ of parity different from that of $K_{i+1}$, so
$j\le i$. The sequence $S_0,\dots,S_h,S,S_{h+1},\dots,S_{k-1}$ consists of $k+1$ arrangements of
$N$ and satisfies \ref{G1}--\ref{G3}; the colour of $x_1$ is moved exactly once, at the step at
which $x_t$ moves.

If $t=2k$, the bead $x_t$ is the last one, and we glue it to its left neighbour $y=x_{2k-1}$
instead. The same argument works with the roles of the two directions interchanged: if $y$
jumps to the right, we first move $x_t$ (together with $x_1$); if $y$ jumps to the left, we first
move $y$ and $z$.
\end{proof}

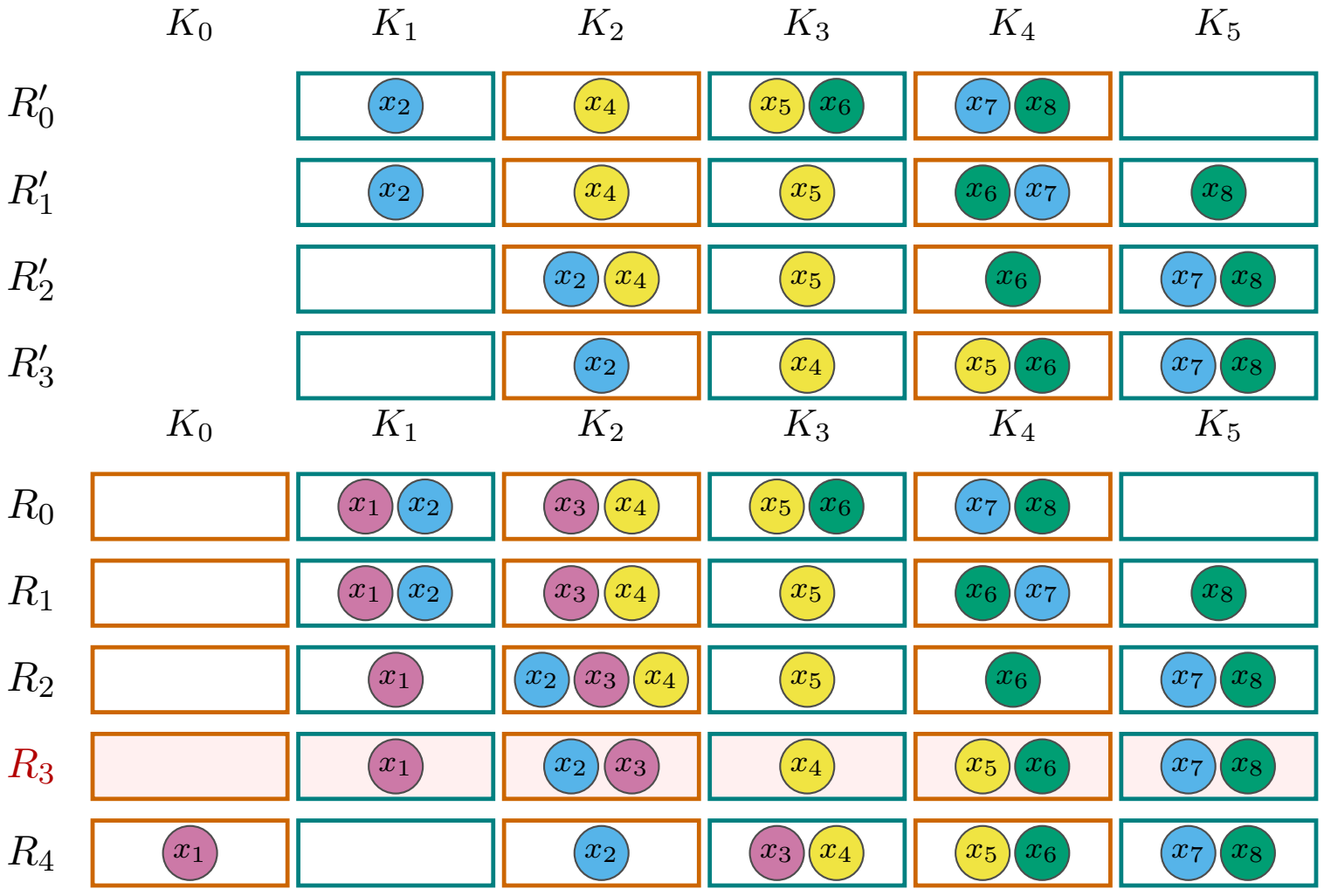
\begin{figure}[ht]
\centering
\begin{tikzpicture}[scale=0.82, every node/.style={transform shape}]
\node[font=\small] at (0.95,0.75) {$K_{0}$};
\node[font=\small] at (2.85,0.75) {$K_{1}$};
\node[font=\small] at (4.75,0.75) {$K_{2}$};
\node[font=\small] at (6.65,0.75) {$K_{3}$};
\node[font=\small] at (8.55,0.75) {$K_{4}$};
\node[font=\small] at (10.45,0.75) {$K_{5}$};
\node[anchor=east] at (-0.15,0.00) {$R'_{0}$};
\draw[teal,line width=0.9pt] (1.95,-0.30) rectangle (3.75,0.30);
\draw[orange!80!black,line width=0.9pt] (3.85,-0.30) rectangle (5.65,0.30);
\draw[teal,line width=0.9pt] (5.75,-0.30) rectangle (7.55,0.30);
\draw[orange!80!black,line width=0.9pt] (7.65,-0.30) rectangle (9.45,0.30);
\draw[teal,line width=0.9pt] (9.55,-0.30) rectangle (11.35,0.30);
\node[circle,draw=black!70,fill=cB,inner sep=0pt,minimum size=5mm,font=\scriptsize] at (2.85,0.00) {$x_{2}$};
\node[circle,draw=black!70,fill=cE,inner sep=0pt,minimum size=5mm,font=\scriptsize] at (4.75,0.00) {$x_{4}$};
\node[circle,draw=black!70,fill=cE,inner sep=0pt,minimum size=5mm,font=\scriptsize] at (6.37,0.00) {$x_{5}$};
\node[circle,draw=black!70,fill=cD,inner sep=0pt,minimum size=5mm,font=\scriptsize] at (6.92,0.00) {$x_{6}$};
\node[circle,draw=black!70,fill=cB,inner sep=0pt,minimum size=5mm,font=\scriptsize] at (8.27,0.00) {$x_{7}$};
\node[circle,draw=black!70,fill=cD,inner sep=0pt,minimum size=5mm,font=\scriptsize] at (8.82,0.00) {$x_{8}$};
\node[anchor=east] at (-0.15,-0.80) {$R'_{1}$};
\draw[teal,line width=0.9pt] (1.95,-1.10) rectangle (3.75,-0.50);
\draw[orange!80!black,line width=0.9pt] (3.85,-1.10) rectangle (5.65,-0.50);
\draw[teal,line width=0.9pt] (5.75,-1.10) rectangle (7.55,-0.50);
\draw[orange!80!black,line width=0.9pt] (7.65,-1.10) rectangle (9.45,-0.50);
\draw[teal,line width=0.9pt] (9.55,-1.10) rectangle (11.35,-0.50);
\node[circle,draw=black!70,fill=cB,inner sep=0pt,minimum size=5mm,font=\scriptsize] at (2.85,-0.80) {$x_{2}$};
\node[circle,draw=black!70,fill=cE,inner sep=0pt,minimum size=5mm,font=\scriptsize] at (4.75,-0.80) {$x_{4}$};
\node[circle,draw=black!70,fill=cE,inner sep=0pt,minimum size=5mm,font=\scriptsize] at (6.65,-0.80) {$x_{5}$};
\node[circle,draw=black!70,fill=cD,inner sep=0pt,minimum size=5mm,font=\scriptsize] at (8.27,-0.80) {$x_{6}$};
\node[circle,draw=black!70,fill=cB,inner sep=0pt,minimum size=5mm,font=\scriptsize] at (8.82,-0.80) {$x_{7}$};
\node[circle,draw=black!70,fill=cD,inner sep=0pt,minimum size=5mm,font=\scriptsize] at (10.45,-0.80) {$x_{8}$};
\node[anchor=east] at (-0.15,-1.60) {$R'_{2}$};
\draw[teal,line width=0.9pt] (1.95,-1.90) rectangle (3.75,-1.30);
\draw[orange!80!black,line width=0.9pt] (3.85,-1.90) rectangle (5.65,-1.30);
\draw[teal,line width=0.9pt] (5.75,-1.90) rectangle (7.55,-1.30);
\draw[orange!80!black,line width=0.9pt] (7.65,-1.90) rectangle (9.45,-1.30);
\draw[teal,line width=0.9pt] (9.55,-1.90) rectangle (11.35,-1.30);
\node[circle,draw=black!70,fill=cB,inner sep=0pt,minimum size=5mm,font=\scriptsize] at (4.47,-1.60) {$x_{2}$};
\node[circle,draw=black!70,fill=cE,inner sep=0pt,minimum size=5mm,font=\scriptsize] at (5.03,-1.60) {$x_{4}$};
\node[circle,draw=black!70,fill=cE,inner sep=0pt,minimum size=5mm,font=\scriptsize] at (6.65,-1.60) {$x_{5}$};
\node[circle,draw=black!70,fill=cD,inner sep=0pt,minimum size=5mm,font=\scriptsize] at (8.55,-1.60) {$x_{6}$};
\node[circle,draw=black!70,fill=cB,inner sep=0pt,minimum size=5mm,font=\scriptsize] at (10.17,-1.60) {$x_{7}$};
\node[circle,draw=black!70,fill=cD,inner sep=0pt,minimum size=5mm,font=\scriptsize] at (10.72,-1.60) {$x_{8}$};
\node[anchor=east] at (-0.15,-2.40) {$R'_{3}$};
\draw[teal,line width=0.9pt] (1.95,-2.70) rectangle (3.75,-2.10);
\draw[orange!80!black,line width=0.9pt] (3.85,-2.70) rectangle (5.65,-2.10);
\draw[teal,line width=0.9pt] (5.75,-2.70) rectangle (7.55,-2.10);
\draw[orange!80!black,line width=0.9pt] (7.65,-2.70) rectangle (9.45,-2.10);
\draw[teal,line width=0.9pt] (9.55,-2.70) rectangle (11.35,-2.10);
\node[circle,draw=black!70,fill=cB,inner sep=0pt,minimum size=5mm,font=\scriptsize] at (4.75,-2.40) {$x_{2}$};
\node[circle,draw=black!70,fill=cE,inner sep=0pt,minimum size=5mm,font=\scriptsize] at (6.65,-2.40) {$x_{4}$};
\node[circle,draw=black!70,fill=cE,inner sep=0pt,minimum size=5mm,font=\scriptsize] at (8.27,-2.40) {$x_{5}$};
\node[circle,draw=black!70,fill=cD,inner sep=0pt,minimum size=5mm,font=\scriptsize] at (8.82,-2.40) {$x_{6}$};
\node[circle,draw=black!70,fill=cB,inner sep=0pt,minimum size=5mm,font=\scriptsize] at (10.17,-2.40) {$x_{7}$};
\node[circle,draw=black!70,fill=cD,inner sep=0pt,minimum size=5mm,font=\scriptsize] at (10.72,-2.40) {$x_{8}$};
\node[font=\small] at (0.95,-2.95) {$K_{0}$};
\node[font=\small] at (2.85,-2.95) {$K_{1}$};
\node[font=\small] at (4.75,-2.95) {$K_{2}$};
\node[font=\small] at (6.65,-2.95) {$K_{3}$};
\node[font=\small] at (8.55,-2.95) {$K_{4}$};
\node[font=\small] at (10.45,-2.95) {$K_{5}$};
\node[anchor=east] at (-0.15,-3.70) {$R_{0}$};
\draw[orange!80!black,line width=0.9pt] (0.05,-4.00) rectangle (1.85,-3.40);
\draw[teal,line width=0.9pt] (1.95,-4.00) rectangle (3.75,-3.40);
\draw[orange!80!black,line width=0.9pt] (3.85,-4.00) rectangle (5.65,-3.40);
\draw[teal,line width=0.9pt] (5.75,-4.00) rectangle (7.55,-3.40);
\draw[orange!80!black,line width=0.9pt] (7.65,-4.00) rectangle (9.45,-3.40);
\draw[teal,line width=0.9pt] (9.55,-4.00) rectangle (11.35,-3.40);
\node[circle,draw=black!70,fill=cC,inner sep=0pt,minimum size=5mm,font=\scriptsize] at (2.57,-3.70) {$x_{1}$};
\node[circle,draw=black!70,fill=cB,inner sep=0pt,minimum size=5mm,font=\scriptsize] at (3.12,-3.70) {$x_{2}$};
\node[circle,draw=black!70,fill=cC,inner sep=0pt,minimum size=5mm,font=\scriptsize] at (4.47,-3.70) {$x_{3}$};
\node[circle,draw=black!70,fill=cE,inner sep=0pt,minimum size=5mm,font=\scriptsize] at (5.03,-3.70) {$x_{4}$};
\node[circle,draw=black!70,fill=cE,inner sep=0pt,minimum size=5mm,font=\scriptsize] at (6.37,-3.70) {$x_{5}$};
\node[circle,draw=black!70,fill=cD,inner sep=0pt,minimum size=5mm,font=\scriptsize] at (6.92,-3.70) {$x_{6}$};
\node[circle,draw=black!70,fill=cB,inner sep=0pt,minimum size=5mm,font=\scriptsize] at (8.27,-3.70) {$x_{7}$};
\node[circle,draw=black!70,fill=cD,inner sep=0pt,minimum size=5mm,font=\scriptsize] at (8.82,-3.70) {$x_{8}$};
\node[anchor=east] at (-0.15,-4.50) {$R_{1}$};
\draw[orange!80!black,line width=0.9pt] (0.05,-4.80) rectangle (1.85,-4.20);
\draw[teal,line width=0.9pt] (1.95,-4.80) rectangle (3.75,-4.20);
\draw[orange!80!black,line width=0.9pt] (3.85,-4.80) rectangle (5.65,-4.20);
\draw[teal,line width=0.9pt] (5.75,-4.80) rectangle (7.55,-4.20);
\draw[orange!80!black,line width=0.9pt] (7.65,-4.80) rectangle (9.45,-4.20);
\draw[teal,line width=0.9pt] (9.55,-4.80) rectangle (11.35,-4.20);
\node[circle,draw=black!70,fill=cC,inner sep=0pt,minimum size=5mm,font=\scriptsize] at (2.57,-4.50) {$x_{1}$};
\node[circle,draw=black!70,fill=cB,inner sep=0pt,minimum size=5mm,font=\scriptsize] at (3.12,-4.50) {$x_{2}$};
\node[circle,draw=black!70,fill=cC,inner sep=0pt,minimum size=5mm,font=\scriptsize] at (4.47,-4.50) {$x_{3}$};
\node[circle,draw=black!70,fill=cE,inner sep=0pt,minimum size=5mm,font=\scriptsize] at (5.03,-4.50) {$x_{4}$};
\node[circle,draw=black!70,fill=cE,inner sep=0pt,minimum size=5mm,font=\scriptsize] at (6.65,-4.50) {$x_{5}$};
\node[circle,draw=black!70,fill=cD,inner sep=0pt,minimum size=5mm,font=\scriptsize] at (8.27,-4.50) {$x_{6}$};
\node[circle,draw=black!70,fill=cB,inner sep=0pt,minimum size=5mm,font=\scriptsize] at (8.82,-4.50) {$x_{7}$};
\node[circle,draw=black!70,fill=cD,inner sep=0pt,minimum size=5mm,font=\scriptsize] at (10.45,-4.50) {$x_{8}$};
\node[anchor=east] at (-0.15,-5.30) {$R_{2}$};
\draw[orange!80!black,line width=0.9pt] (0.05,-5.60) rectangle (1.85,-5.00);
\draw[teal,line width=0.9pt] (1.95,-5.60) rectangle (3.75,-5.00);
\draw[orange!80!black,line width=0.9pt] (3.85,-5.60) rectangle (5.65,-5.00);
\draw[teal,line width=0.9pt] (5.75,-5.60) rectangle (7.55,-5.00);
\draw[orange!80!black,line width=0.9pt] (7.65,-5.60) rectangle (9.45,-5.00);
\draw[teal,line width=0.9pt] (9.55,-5.60) rectangle (11.35,-5.00);
\node[circle,draw=black!70,fill=cC,inner sep=0pt,minimum size=5mm,font=\scriptsize] at (2.85,-5.30) {$x_{1}$};
\node[circle,draw=black!70,fill=cB,inner sep=0pt,minimum size=5mm,font=\scriptsize] at (4.20,-5.30) {$x_{2}$};
\node[circle,draw=black!70,fill=cC,inner sep=0pt,minimum size=5mm,font=\scriptsize] at (4.75,-5.30) {$x_{3}$};
\node[circle,draw=black!70,fill=cE,inner sep=0pt,minimum size=5mm,font=\scriptsize] at (5.30,-5.30) {$x_{4}$};
\node[circle,draw=black!70,fill=cE,inner sep=0pt,minimum size=5mm,font=\scriptsize] at (6.65,-5.30) {$x_{5}$};
\node[circle,draw=black!70,fill=cD,inner sep=0pt,minimum size=5mm,font=\scriptsize] at (8.55,-5.30) {$x_{6}$};
\node[circle,draw=black!70,fill=cB,inner sep=0pt,minimum size=5mm,font=\scriptsize] at (10.17,-5.30) {$x_{7}$};
\node[circle,draw=black!70,fill=cD,inner sep=0pt,minimum size=5mm,font=\scriptsize] at (10.72,-5.30) {$x_{8}$};
\node[anchor=east] at (-0.15,-6.10) {\textcolor{red!70!black}{$R_{3}$}};
\draw[orange!80!black,line width=0.9pt,fill=red!6] (0.05,-6.40) rectangle (1.85,-5.80);
\draw[teal,line width=0.9pt,fill=red!6] (1.95,-6.40) rectangle (3.75,-5.80);
\draw[orange!80!black,line width=0.9pt,fill=red!6] (3.85,-6.40) rectangle (5.65,-5.80);
\draw[teal,line width=0.9pt,fill=red!6] (5.75,-6.40) rectangle (7.55,-5.80);
\draw[orange!80!black,line width=0.9pt,fill=red!6] (7.65,-6.40) rectangle (9.45,-5.80);
\draw[teal,line width=0.9pt,fill=red!6] (9.55,-6.40) rectangle (11.35,-5.80);
\node[circle,draw=black!70,fill=cC,inner sep=0pt,minimum size=5mm,font=\scriptsize] at (2.85,-6.10) {$x_{1}$};
\node[circle,draw=black!70,fill=cB,inner sep=0pt,minimum size=5mm,font=\scriptsize] at (4.47,-6.10) {$x_{2}$};
\node[circle,draw=black!70,fill=cC,inner sep=0pt,minimum size=5mm,font=\scriptsize] at (5.03,-6.10) {$x_{3}$};
\node[circle,draw=black!70,fill=cE,inner sep=0pt,minimum size=5mm,font=\scriptsize] at (6.65,-6.10) {$x_{4}$};
\node[circle,draw=black!70,fill=cE,inner sep=0pt,minimum size=5mm,font=\scriptsize] at (8.27,-6.10) {$x_{5}$};
\node[circle,draw=black!70,fill=cD,inner sep=0pt,minimum size=5mm,font=\scriptsize] at (8.82,-6.10) {$x_{6}$};
\node[circle,draw=black!70,fill=cB,inner sep=0pt,minimum size=5mm,font=\scriptsize] at (10.17,-6.10) {$x_{7}$};
\node[circle,draw=black!70,fill=cD,inner sep=0pt,minimum size=5mm,font=\scriptsize] at (10.72,-6.10) {$x_{8}$};
\node[anchor=east] at (-0.15,-6.90) {$R_{4}$};
\draw[orange!80!black,line width=0.9pt] (0.05,-7.20) rectangle (1.85,-6.60);
\draw[teal,line width=0.9pt] (1.95,-7.20) rectangle (3.75,-6.60);
\draw[orange!80!black,line width=0.9pt] (3.85,-7.20) rectangle (5.65,-6.60);
\draw[teal,line width=0.9pt] (5.75,-7.20) rectangle (7.55,-6.60);
\draw[orange!80!black,line width=0.9pt] (7.65,-7.20) rectangle (9.45,-6.60);
\draw[teal,line width=0.9pt] (9.55,-7.20) rectangle (11.35,-6.60);
\node[circle,draw=black!70,fill=cC,inner sep=0pt,minimum size=5mm,font=\scriptsize] at (0.95,-6.90) {$x_{1}$};
\node[circle,draw=black!70,fill=cB,inner sep=0pt,minimum size=5mm,font=\scriptsize] at (4.75,-6.90) {$x_{2}$};
\node[circle,draw=black!70,fill=cC,inner sep=0pt,minimum size=5mm,font=\scriptsize] at (6.37,-6.90) {$x_{3}$};
\node[circle,draw=black!70,fill=cE,inner sep=0pt,minimum size=5mm,font=\scriptsize] at (6.92,-6.90) {$x_{4}$};
\node[circle,draw=black!70,fill=cE,inner sep=0pt,minimum size=5mm,font=\scriptsize] at (8.27,-6.90) {$x_{5}$};
\node[circle,draw=black!70,fill=cD,inner sep=0pt,minimum size=5mm,font=\scriptsize] at (8.82,-6.90) {$x_{6}$};
\node[circle,draw=black!70,fill=cB,inner sep=0pt,minimum size=5mm,font=\scriptsize] at (10.17,-6.90) {$x_{7}$};
\node[circle,draw=black!70,fill=cD,inner sep=0pt,minimum size=5mm,font=\scriptsize] at (10.72,-6.90) {$x_{8}$};
\end{tikzpicture}
\caption{The induction step of Theorem~\ref{thm:gauss} for the Gauss necklace
$a\,b\,a\,c\,c\,d\,b\,d$ (colours $a,b,c,d$ shown in magenta, light blue, yellow and green).
Top: arrangements of $N'$. Bottom: arrangements of $N$; the inserted arrangement $R_3$ is
highlighted.}
\label{fig:gauss-example}
\end{figure}

\begin{example}
Let $N=x_1\cdots x_8$ be the Gauss necklace with colours $a\,b\,a\,c\,c\,d\,b\,d$, so that $t=3$
and $y=x_4$. Figure~\ref{fig:gauss-example} shows a sequence $R'_0,\dots,R'_3$ for
$N'=x_2x_4x_5x_6x_7x_8$ and the sequence $R_0,\dots,R_4$ for $N$ produced by the proof. The bead
$y=x_4$ jumps to the right in the last step of $R'$, so the arrangement $R_3$ is inserted, in
which $x_4$ and $x_5$ move first; in the last step $x_1$ and $x_3$ move. The corresponding
bisections are
\[
\mathsf{BBAABBAA},\ \mathsf{BBAABAAB},\ \mathsf{BAAABABB},\ \mathsf{BAABAABB},\ \mathsf{AABBAABB},
\]
with $3,4,4,4,3$ cuts, and the last one is the complement of the first one.
\end{example}

The bound of Theorem~\ref{thm:gauss} is attained: a computer search shows that for every
$2\le k\le5$ there are Gauss necklaces with $\cut(N)=k+1$, for instance $abcddbca$, for which also
$f(N)=1$. In particular $\cut(N)-f(N)$ can be as large as $4$, and the inequality
$\cut(N)\le f(N)+2$ fails. In fact it fails already for two colours: the necklace
$aabbaaaaabab$ has $f(N)=1$ and $\cut(N)=4$.

\subsection{\texorpdfstring{Necklaces with $\cut(N)>k+1$}{Necklaces with cut(N)>k+1}}
We now show that the inequality $\cut(N)\le k+1$ does not hold in general.

\begin{proposition}\label{prop:counter}
The necklace $N_0=a^6b^2a^2=x_1x_2\cdots x_{10}$, in which $x_7,x_8$ have colour $b$ and all other
beads colour $a$, satisfies $\cut(N_0)=4$.
\end{proposition}

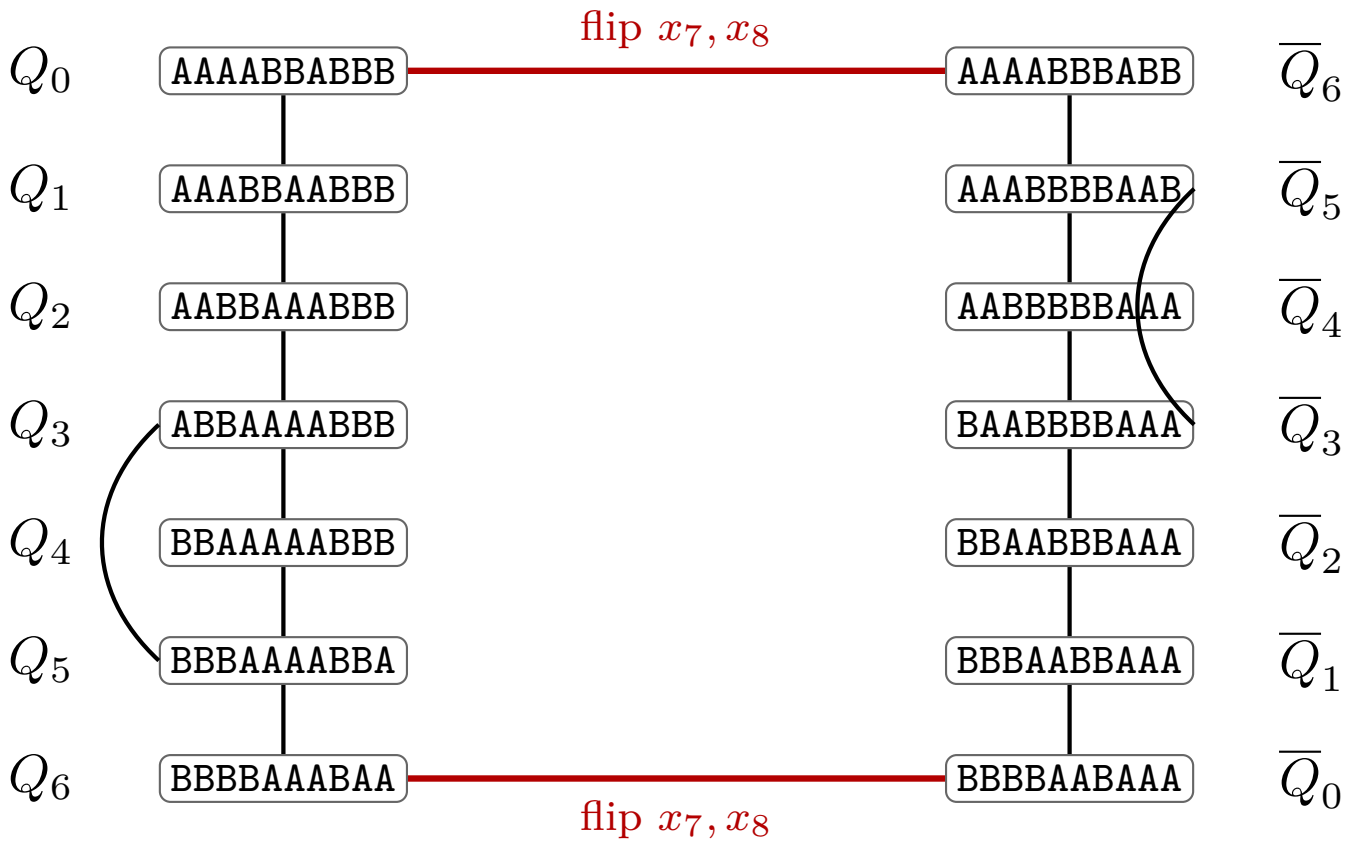
\begin{figure}[ht]
\centering
\begin{tikzpicture}[yscale=0.78,
  st/.style={draw=black!60,rounded corners=2pt,fill=white,inner sep=2pt,font=\scriptsize\ttfamily}]
  \foreach \j/\w in {0/AAAABBABBB,1/AAABBAABBB,2/AABBAAABBB,3/ABBAAAABBB,4/BBAAAAABBB,5/BBBAAAABBA,6/BBBBAAABAA}{
    \node[st] (Q\j) at (0,-\j) {\w};
    \node[font=\small,anchor=east] at (-1.25,-\j) {$Q_{\j}$};
  }
  \foreach \j/\w in {6/AAAABBBABB,5/AAABBBBAAB,4/AABBBBBAAA,3/BAABBBBAAA,2/BBAABBBAAA,1/BBBAABBAAA,0/BBBBAABAAA}{
    \pgfmathtruncatemacro{\y}{6-\j}
    \node[st] (R\j) at (5.2,-\y) {\w};
    \node[font=\small,anchor=west] at (6.45,-\y) {$\co{Q}_{\j}$};
  }
  \foreach \a/\b in {0/1,1/2,2/3,3/4,4/5,5/6}{\draw[thick] (Q\a) -- (Q\b); \draw[thick] (R\a) -- (R\b);}
  \draw[thick] (Q3.west) to[bend right=40] (Q5.west);
  \draw[thick] (R3.east) to[bend left=40] (R5.east);
  \draw[very thick,red!70!black] (Q0) -- (R6) node[midway,above,font=\scriptsize] {flip $x_7,x_8$};
  \draw[very thick,red!70!black] (Q6) -- (R0) node[midway,below,font=\scriptsize] {flip $x_7,x_8$};
\end{tikzpicture}
\caption{The fourteen fair bisections of $a^6b^2a^2$ with at most three cuts and the flips
between them (positions $7,8$ carry the beads of colour $b$). Every walk from $Q_s$ to
$\co Q_s$ has length at least $6>m=5$.}
\label{fig:counter}
\end{figure}

\begin{proof}
The flipping sequence in Table~\ref{tab:counter} shows that $\cut(N_0)\le4$. Suppose that there
is a flipping sequence of fair bisections with at most three cuts each, and let us encode the
bisections by words $p_1\cdots p_{10}$ over $\{\mathsf A,\mathsf B\}$. In every fair bisection
$p_7\neq p_8$; by symmetry (exchanging the letters) we may assume that the first bisection has
$p_7p_8=\mathsf{AB}$.

\emph{Step 1: the fair bisections with at most three cuts and $p_7p_8=\mathsf{AB}$.} Write
$u=p_1\cdots p_6$ and $w=p_9p_{10}$, and let $\mathrm{ch}(\cdot)$ denote the number of changes of
letters in a word. The number of cuts is $\mathrm{ch}(u\mathsf A)+1+\mathrm{ch}(\mathsf Bw)$, so
$\mathrm{ch}(u\mathsf A)+\mathrm{ch}(\mathsf Bw)\le2$; moreover $u$ and $w$ together contain
exactly four letters $\mathsf A$. If $w=\mathsf{BB}$, then $u$ contains four letters $\mathsf A$
and $u\mathsf A$ has at most two changes, so $u=\mathsf A^j\mathsf{BB}\mathsf A^{4-j}$ with
$0\le j\le4$. If $w\in\{\mathsf{BA},\mathsf{AA}\}$, then $\mathrm{ch}(u\mathsf A)\le1$, so
$u=\mathsf B^j\mathsf A^{6-j}$, and counting the letters $\mathsf A$ gives $u=\mathsf{BBBAAA}$ for
$w=\mathsf{BA}$ and $u=\mathsf{BBBBAA}$ for $w=\mathsf{AA}$. If $w=\mathsf{AB}$, then $u=\mathsf
A^6$, which has too many letters $\mathsf A$. Hence there are exactly seven such bisections:
\[
\begin{array}{lll}
Q_0=\mathsf{AAAABB\,AB\,BB}, & Q_1=\mathsf{AAABBA\,AB\,BB}, & Q_2=\mathsf{AABBAA\,AB\,BB},\\
Q_3=\mathsf{ABBAAA\,AB\,BB}, & Q_4=\mathsf{BBAAAA\,AB\,BB}, & Q_5=\mathsf{BBBAAA\,AB\,BA},\\
Q_6=\mathsf{BBBBAA\,AB\,AA}. & &
\end{array}
\]
The fair bisections with at most three cuts and $p_7p_8=\mathsf{BA}$ are their complements
$\co{Q}_0,\dots,\co{Q}_6$.

\emph{Step 2: the flip graph.} Two fair bisections differ by a flip if and only if their words
differ in exactly two positions. A direct inspection shows that among $Q_0,\dots,Q_6$ the pairs
differing by a flip are $\{Q_j,Q_{j+1}\}$ for $0\le j\le5$ and $\{Q_3,Q_5\}$; the same holds for
the complements. In particular the distance between $Q_0$ and $Q_6$ in this graph equals $5$
(Figure~\ref{fig:counter}). A bisection $Q_j$ differs by a flip from some $\co{Q}_l$ only if the
flip exchanges $x_7$ and $x_8$, that is, $Q_j$ and $\co Q_l$ agree outside positions $7,8$; this
happens only for $\{Q_0,\co Q_6\}$ and $\{Q_6,\co Q_0\}$.

\emph{Step 3: counting.} A flipping sequence of our necklace has $m=5$ steps and the pair
$x_7,x_8$ is flipped in exactly one of them. So it is a walk of length $5$ in the graph of
Figure~\ref{fig:counter} which starts at some $Q_s$, ends at $\co Q_s$, and uses exactly one of
the edges $Q_0\co Q_6$, $Q_6\co Q_0$. If it uses $Q_6\co Q_0$, its length is at least
$\mathrm{dist}(Q_s,Q_6)+1+\mathrm{dist}(\co Q_0,\co Q_s)\ge \mathrm{dist}(Q_0,Q_6)+1=6$, by the
triangle inequality; the other case is symmetric. This contradiction proves $\cut(N_0)\ge4$.
\end{proof}

\begin{table}[ht]
\centering
\renewcommand{\arraystretch}{1.1}
\begin{tabular}{c|cccccc|cc|cc|c}
\toprule
 & $x_1$ & $x_2$ & $x_3$ & $x_4$ & $x_5$ & $x_6$ & $x_7$ & $x_8$ & $x_9$ & $x_{10}$ & cuts\\
\midrule
$P_0$ & A&A&A&A&B&B&A&B&B&B & 3\\
$P_1$ & B&A&A&A&A&B&A&B&B&B & 4\\
$P_2$ & B&B&A&A&A&A&A&B&B&B & 2\\
$P_3$ & B&B&B&A&A&A&A&B&A&B & 4\\
$P_4$ & B&B&B&B&A&A&A&B&A&A & 3\\
$P_5$ & B&B&B&B&A&A&B&A&A&A & 3\\
\bottomrule
\end{tabular}
\medskip
\caption{A flipping sequence of fair bisections of $N_0=a^6b^2a^2$ with at most four cuts. The
flipped pairs are $(x_1,x_5)$, $(x_2,x_6)$, $(x_3,x_9)$, $(x_4,x_{10})$ and $(x_7,x_8)$.}
\label{tab:counter}
\end{table}

\begin{proposition}\label{prop:append}
Let $N$ be a necklace and let $N'=Ncc$ be obtained by appending two beads of a new colour $c$.
Then $\cut(N')\ge\cut(N)+1$. Consequently, for every $k\ge2$ there is a necklace with $k$
colours and $\cut(N)\ge k+2$.
\end{proposition}

\begin{proof}
Take a flipping sequence of fair bisections of $N'$ with at most $r$ cuts each. The two beads of
colour $c$ are always in different parts, so there is always a cut between them, and deleting
them leaves a fair bisection of $N$ with at most $r-1$ cuts. The two consecutive bisections
related by the flip of the beads of colour $c$ give the same bisection of $N$; deleting one of
them we obtain a flipping sequence of fair bisections of $N$ with at most $r-1$ cuts. Hence
$\cut(N)\le\cut(N')-1$. The second statement follows by applying this $k-2$ times to $N_0$ of
Proposition~\ref{prop:counter}.
\end{proof}

We have computed $\cut(N)$ for all necklaces with up to $16$ beads for $k=2$, up to $14$ beads
for $k=3$ and up to $12$ beads for $k=4$; see Table~\ref{tab:cutdata}. Together with random
searches among longer necklaces (up to $20$ beads, $k\le5$), these computations never produced a
necklace with $\cut(N)>k+2$. For instance, two disjoint copies of the gadget, $a^6b^2a^2c^6d^2c^2$,
have $\cut(N)=6=k+2$.

\begin{question}\label{q:k+2}
Is $\cut(N)\le k+2$ for every necklace $N$ with $k$ colours? Is $\cut(N)\le k+C$ for some
absolute constant $C$?
\end{question}

\subsection{Walks instead of flipping sequences}\label{sec:walks}
For EF1 alone it is not necessary that every bead changes sides exactly once. Let the
\emph{flip graph} $\mathcal G_r(N)$ have as vertices the fair bisections of $N$ with at most $r$
cuts, two of them being adjacent if they differ by a flip of two beads of the same colour.

\begin{proposition}\label{prop:walks}
If $\mathcal G_r(N)$ contains a walk from some bisection $(A,B)$ to $(B,A)$, then for every
valuation $N$ has a fair EF1 bisection with at most $r$ cuts.
\end{proposition}

\begin{proof}
Along the walk the difference $v(A)-v(B)$ changes its (weak) sign, so two adjacent vertices have
differences of opposite signs, and one of them is EF1 by the Flip Lemma~\ref{lem:flip}.
\end{proof}

For the necklace $N_0=a^6b^2a^2$ of Proposition~\ref{prop:counter}, the graph $\mathcal G_3(N_0)$ is
the graph of Figure~\ref{fig:counter}, and it is connected: for instance
$Q_0,\co Q_6,\co Q_5,\co Q_3,\co Q_2,\co Q_1,\co Q_0$ is a walk of length $6$ from $Q_0$ to its
complement. So three cuts suffice for $N_0$ simultaneously for all valuations, although
$\cut(N_0)=4$: the fourth cut in Proposition~\ref{prop:counter} is the price for flipping every bead
only once. (This requirement does matter for the stronger Darboux property of
Section~\ref{sec:twosets}; see Remark~\ref{rem:once}.) We checked $400$ random necklaces with
$k\le3$ colours and at most $12$ beads, both random and ``blocky'', and in every case
$\mathcal G_{k+1}(N)$ contained a walk from a bisection to its complement.

\begin{conjecture}\label{conj:walks}
For every necklace $N$ with $k$ colours, each occurring an even number of times, the flip graph
$\mathcal G_{k+1}(N)$ contains a walk from some fair bisection to its complement.
\end{conjecture}

By Proposition~\ref{prop:walks}, Conjecture~\ref{conj:walks} would give a proof of the EF1 part of
Theorem~\ref{thm:two} which does not depend on the valuation and does not use the Hobby--Rice
theorem.

\begin{table}[ht]
\centering
\renewcommand{\arraystretch}{1.1}
\begin{tabular}{cc|r|rrrrr}
\toprule
$k$ & $n$ & \#necklaces & $\cut=2$ & $\cut=3$ & $\cut=4$ & $\cut=5$ & $\cut=6$\\
\midrule
2 & 8  & 39    & 5  & 34    & --     & & \\
2 & 10 & 135   & 9  & 122   & 4      & & \\
2 & 12 & 543   & 19 & 472   & 52     & & \\
2 & 14 & 2079  & 35 & 1677  & 367    & & \\
2 & 16 & 8319  & 71 & 6077  & 2171   & & \\
\midrule
3 & 8  & 114   & 4  & 68    & 42     & --   & \\
3 & 10 & 1145  & 15 & 556   & 569    & 5    & \\
3 & 12 & 10680 & 50 & 3903  & 6594   & 133  & \\
3 & 14 & 98021 & 160 & 25505 & 70090 & 2266 & \\
\midrule
4 & 8  & 65    & 1  & 23    & 31     & 10   & --\\
4 & 10 & 1610  & 6  & 386   & 948    & 270  & --\\
4 & 12 & 33235 & 37 & 4954  & 21071  & 7164 & 9\\
\bottomrule
\end{tabular}
\medskip
\caption{The distribution of $\cut(N)$ over all necklaces with $k$ colours (each colour used, an
even number of times) and $n$ beads, counted up to reversal and renaming of colours. The
values $\cut(N)=k+2$ do occur, but never more.}
\label{tab:cutdata}
\end{table}

\section{Three thieves: one colour}\label{sec:more}

In this section we prove Theorem~\ref{thm:one-intro} for three thieves; the case of two thieves
is Corollary~\ref{cor:k1}.

Since all beads have the same colour, a fair splitting simply gives the same number
of beads to every thief. We write the values as a sequence $a_0,a_1,\dots,a_{n-1}\ge0$ (indexing
from zero simplifies the computations modulo $n$), and for a set $B$ of indices
$v(B)=\sum_{i\in B}a_i$; the notation $\M,\lo,\I$ of Section~\ref{sec:prelim} refers to these
values. A set of $r$ cuts is given by integers $0\le c_1\le\dots\le c_r\le n$, which determine the
$r+1$ \emph{parts} $\{0,\dots,c_1-1\},\{c_1,\dots,c_2-1\},\dots,\{c_r,\dots,n-1\}$ (coinciding
cuts, giving empty parts, are allowed).

\begin{theorem}\label{thm:three}
Let $m\ge1$, $n=3m$ and $a_0,\dots,a_{n-1}\ge0$. There are four cuts and an assignment of each of
the five parts to one of three sets $B_1,B_2,B_3$ such that $|B_1|=|B_2|=|B_3|=m$ and
$B_1,B_2,B_3$ are EF1.
\end{theorem}

By Theorem~\ref{thm:lower} (with $k=1$) the number of cuts is optimal. As explained in the
introduction, it agrees with the continuous necklace splitting theorem for two measures (the
number of beads and the value), which needs $(t-1)\cdot2$ cuts for $t$ thieves.

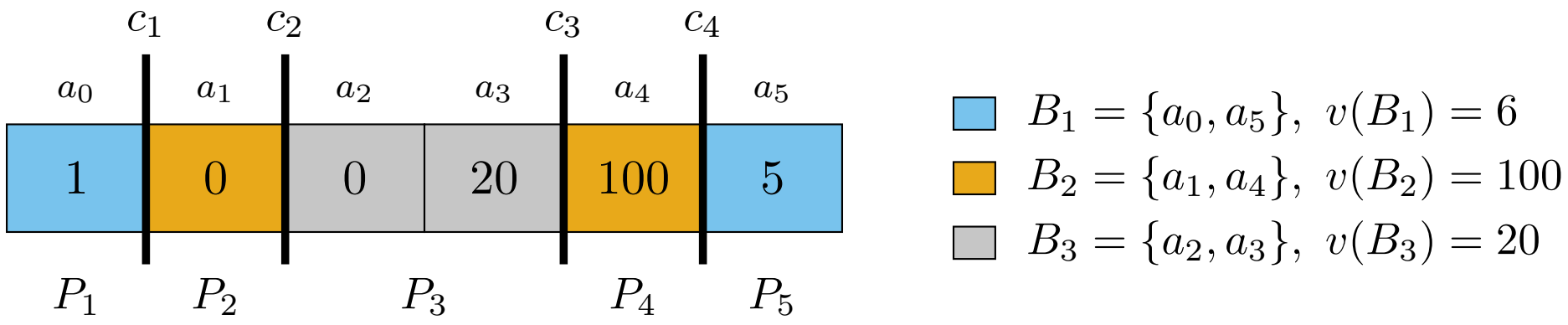
\begin{figure}[ht]
\centering
\begin{tikzpicture}[x=1.1cm,y=0.85cm]
  \foreach \i/\w/\k in {0/1/kolY,1/0/kolZ,2/0/kolX,3/20/kolX,4/100/kolZ,5/5/kolY}{
    \filldraw[fill=\k] (\i,0) rectangle ++(1,1);
    \node at (\i+0.5,0.5) {$\w$};
    \node[font=\scriptsize] at (\i+0.5,1.3) {$a_{\i}$};
  }
  \foreach \c/\j in {1/1,2/2,4/3,5/4}{
    \draw[line width=1.8pt] (\c,-0.3) -- (\c,1.65);
    \node[font=\small,above] at (\c,1.65) {$c_{\j}$};
  }
  \foreach \x/\j in {0.5/1,1.5/2,3/3,4.5/4,5.5/5}
    \node[font=\small] at (\x,-0.6) {$P_{\j}$};
  \foreach \k/\t [count=\r] in {kolY/{B_1=\{a_0,a_5\},\ v(B_1)=6},
                                kolZ/{B_2=\{a_1,a_4\},\ v(B_2)=100},
                                kolX/{B_3=\{a_2,a_3\},\ v(B_3)=20}}{
    \filldraw[fill=\k] (6.8,1.55-0.6*\r) rectangle ++(0.3,0.3);
    \node[anchor=west,font=\small] at (7.2,1.7-0.6*\r) {$\t$};
  }
\end{tikzpicture}
\caption{Example~\ref{ex:1}: the cuts $c_1,\dots,c_4$ split the sequence into the parts
$P_1,\dots,P_5$; the colour of a part shows the set to which it is assigned. The EF1 intervals are
$\I(B_1)=[1,6]$, $\I(B_2)=[0,100]$, $\I(B_3)=[0,20]$, with common part $[1,6]$.}
\label{fig:ex1}
\end{figure}

\begin{example}\label{ex:1}
Let $(a_0,\dots,a_5)=(1,0,0,20,100,5)$, so $m=2$. The cuts $(c_1,c_2,c_3,c_4)=(1,2,4,5)$ give the
parts $(1)\,|\,(0)\,|\,(0,20)\,|\,(100)\,|\,(5)$, which we assign as
$B_1=\{a_0,a_5\}$ (sum $6$), $B_2=\{a_1,a_4\}$ (sum $100$) and $B_3=\{a_2,a_3\}$ (sum $20$). After
removing the largest term the sums become $1,0,0$, none of which exceeds the smallest sum $6$, so
the sets are EF1 (Figure~\ref{fig:ex1}). The sums cannot be close in absolute terms, since the set
containing $100$ has sum larger than $\tfrac13\cdot126$.
\end{example}

\paragraph{Plan of the proof of Theorem~\ref{thm:three}.}
By Lemma~\ref{lem:intervals}(a), EF1 means that the three EF1 intervals have a common point. We
close the sequence into a circle; it suffices to find two disjoint arcs $Y,Z$ of length $m$ such
that $Y$, $Z$ and the rest $X$ are EF1 (Section~\ref{sec:circle}). For a fixed arc $Y=Y_p$, the
remaining $2m$ terms are split into an arc $Z$ and the rest $X$; the key
Lemma~\ref{lem:darboux} says that the set of ``common levels'' $q$ attainable by such splits is a
whole interval $[L_p,H_p]$. It then remains to find $p$ for which the EF1 interval of $Y_p$ meets
$[L_p,H_p]$; this is done by a sign-change argument (Lemmas~\ref{lem:triples}
and~\ref{lem:neighbours}).

\subsection{Reduction to the circle}\label{sec:circle}
From now on indices are taken modulo $n$, i.e., as elements of $\Z_n$. For $p\in\Z_n$ and
$0\le h\le n$ the \emph{arc} $\arc{p}{p+h}=\{p,p+1,\dots,p+h-1\}$ has length $h$.

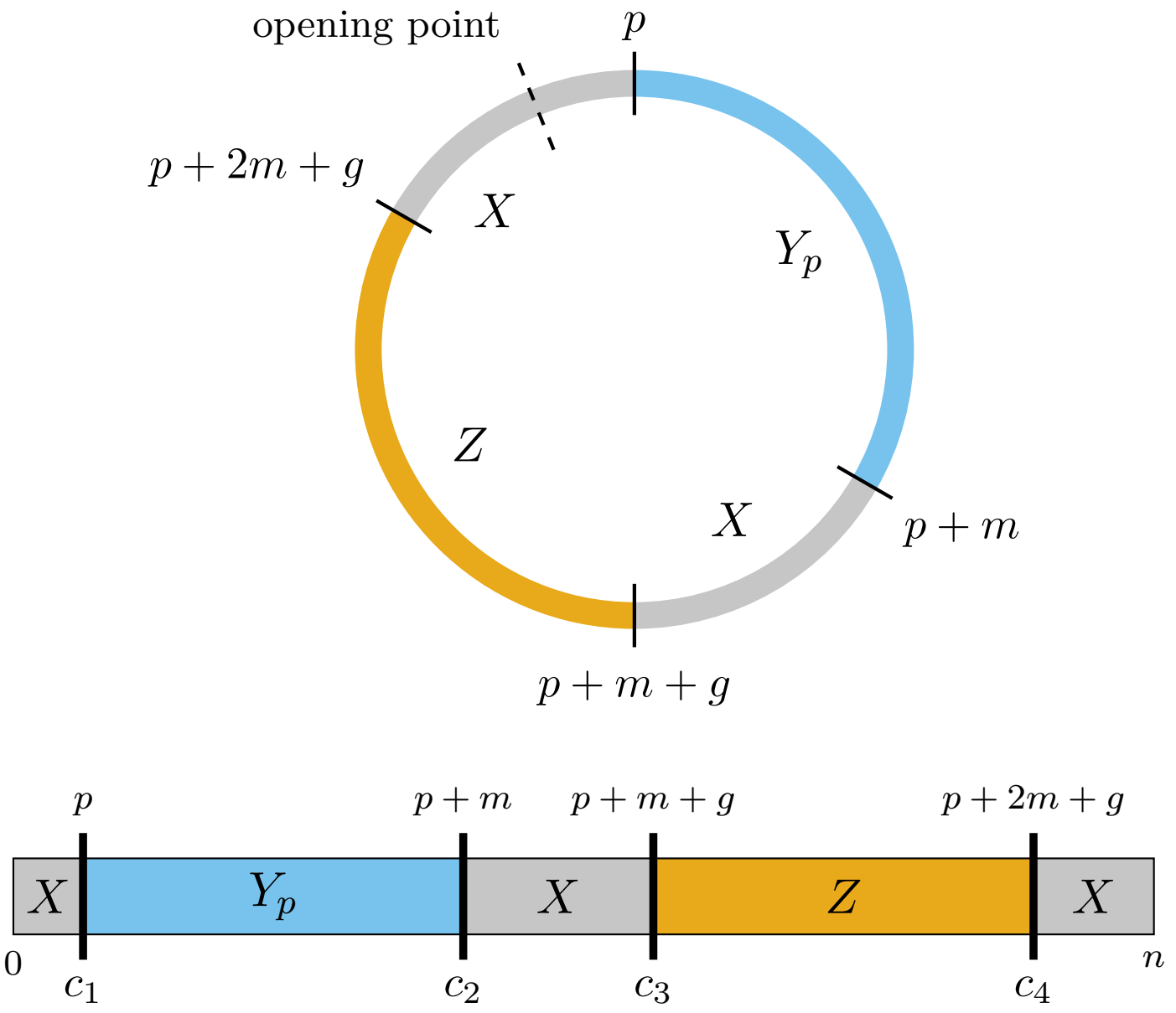
\begin{figure}[ht]
\centering
\begin{tikzpicture}[scale=1.0]
  \def\R{2.1}
  \draw[line width=6pt, kolY]   (90:\R)   arc[start angle=90,   end angle=-30,  radius=\R];
  \draw[line width=6pt, kolX]   (-30:\R)  arc[start angle=-30,  end angle=-90,  radius=\R];
  \draw[line width=6pt, kolZ]   (-90:\R)  arc[start angle=-90,  end angle=-210, radius=\R];
  \draw[line width=6pt, kolX]   (-210:\R) arc[start angle=-210, end angle=-270, radius=\R];
  \foreach \a in {90,-30,-90,-210} \draw[thick] (\a:\R-0.25) -- (\a:\R+0.25);
  \node at (30:\R-0.6)   {$Y_p$};
  \node at (-60:\R-0.55) {$X$};
  \node at (-150:\R-0.6) {$Z$};
  \node at (135:\R-0.55) {$X$};
  \node[font=\small] at (90:\R+0.45)   {$p$};
  \node[font=\small,anchor=north west] at (-30:\R+0.2)  {$p+m$};
  \node[font=\small,anchor=north] at (-90:\R+0.3)  {$p+m+g$};
  \node[font=\small,anchor=south east] at (-210:\R+0.2) {$p+2m+g$};
  \draw[dashed,thick] (112:\R-0.4) -- (112:\R+0.4);
  \node[font=\footnotesize,anchor=south east] at (112:\R+0.35) {opening point};
\end{tikzpicture}

\bigskip
\begin{tikzpicture}[x=1cm,y=1cm]
  \foreach \a/\b/\k/\t in {0/0.55/kolX/X, 0.55/3.55/kolY/Y_p, 3.55/5.05/kolX/X,
                           5.05/8.05/kolZ/Z, 8.05/9/kolX/X}{
    \filldraw[fill=\k] (\a,0) rectangle (\b,0.6);
    \node at ({(\a+\b)/2},0.3) {$\t$};
  }
  \foreach \x/\j/\l in {0.55/1/p, 3.55/2/p+m, 5.05/3/p+m+g, 8.05/4/p+2m+g}{
    \draw[line width=1.8pt] (\x,-0.2) -- (\x,0.8);
    \node[font=\scriptsize,above] at (\x,0.8) {$\l$};
    \node[font=\small,below] at (\x,-0.2) {$c_{\j}$};
  }
  \node[font=\scriptsize,below] at (0,0) {$0$};
  \node[font=\scriptsize,below] at (9,0) {$n$};
\end{tikzpicture}
\caption{The configuration in the proof of Theorem~\ref{thm:three}: the arc $Y_p=\arc{p}{p+m}$,
the arc $Z=\arc{p+m+g}{p+2m+g}$ inside $K_p=\arc{p+m}{p+3m}$, and $X=K_p\setminus Z$. The sets
change only at the endpoints of the two arcs (ticks), so opening the circle between $a_{n-1}$ and
$a_0$ gives at most five blocks on the line; below, the same
partition on the line, of the form $X\,|\,Y_p\,|\,X\,|\,Z\,|\,X$ with the cuts $c_1,\dots,c_4$.}
\label{fig:circle}
\end{figure}

Let $Y,Z\subseteq\Z_n$ be disjoint arcs of length $m$ and $X=\Z_n\setminus(Y\cup Z)$. Going around
the circle, we pass from one of the sets $X,Y,Z$ to another only at the endpoints of $Y$ and $Z$,
that is, at most four times. Opening the circle between $a_{n-1}$ and $a_0$ we therefore obtain at
most five blocks of consecutive terms, each contained in one of the sets $X,Y,Z$
(Figure~\ref{fig:circle}). Thus two disjoint arcs of length $m$ and the rest can always be realized
on the line with four cuts.

\subsection{Proof of the discrete Darboux property}\label{sec:darboux}
We prove Lemma~\ref{lem:darboux}. In both proofs we use the sets
\[
D_i=A_{i-1}\setminus\{a_i\}=A_i\setminus\{b_i\},\qquad
E_i=B_{i-1}\setminus\{b_i\}=B_i\setminus\{a_i\}\qquad(1\le i\le\mu).
\]
As $A_{i-1}=D_i+a_i$, $A_i=D_i+b_i$, $B_{i-1}=E_i+b_i$ and $B_i=E_i+a_i$,
Lemma~\ref{lem:intervals}(b) gives
\begin{equation}\label{eq:common}
v(D_i)\in\I(A_{i-1})\cap\I(A_i),\qquad v(E_i)\in\I(B_{i-1})\cap\I(B_i).
\end{equation}

\begin{proof}[Proof of \textup{(a)}]
Let $\kappa_i=1$ if $\lo(A_i)>v(B_i)$, $\kappa_i=-1$ if $\lo(B_i)>v(A_i)$, and $\kappa_i=0$
otherwise. The first two conditions cannot hold simultaneously, since together they would give
$\lo(A_i)>v(B_i)\ge\lo(B_i)>v(A_i)\ge\lo(A_i)$. Moreover $\kappa_i=0$ if and only if
$\alpha_i\le\omega_i$, and $\kappa_\mu=-\kappa_0$. Suppose that $\kappa$ never vanishes. Then
$\kappa_{i-1}$ and $\kappa_i$ have opposite signs for some $i$; exchanging the roles of $A$ and $B$
if necessary (the sequence $(B_i,A_i)$ is also a flipping sequence) we may assume that
$\kappa_{i-1}=1$ and $\kappa_i=-1$. By \eqref{eq:common},
\[
v(D_i)\ge\lo(A_{i-1})>v(B_{i-1})\ge v(E_i)\quad\text{and}\quad v(E_i)\ge\lo(B_i)>v(A_i)\ge v(D_i),
\]
a contradiction.
\end{proof}

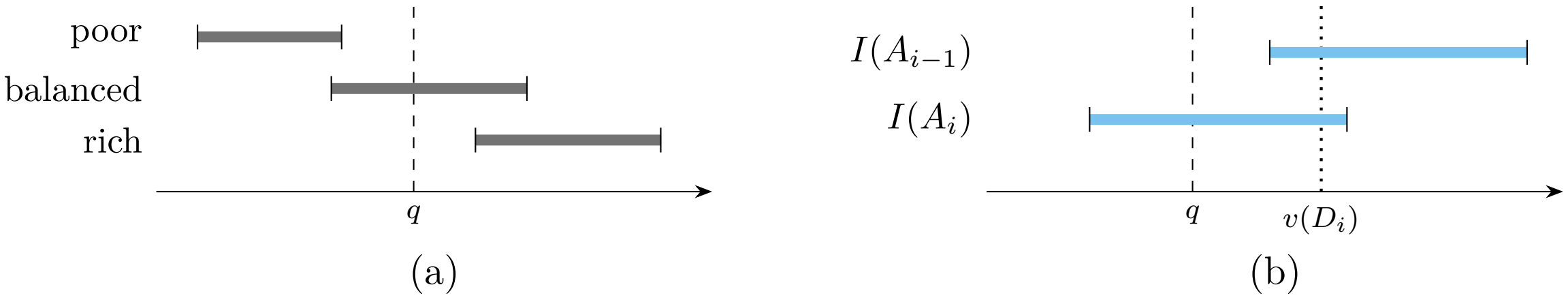
\begin{figure}[ht]
\centering
\begin{tikzpicture}[x=0.5cm,y=1cm]
  \draw[-{Stealth}] (0,0) -- (10.8,0);
  \draw[dashed] (5,0) -- (5,1.85);
  \node[below,font=\scriptsize] at (5,0) {$q$};
  \odc{1.5}{0.8}{3.6}{black!55}
  \odc{1.0}{3.4}{7.2}{black!55}
  \odc{0.5}{6.2}{9.8}{black!55}
  \node[left,font=\small] at (0,1.5) {poor};
  \node[left,font=\small] at (0,1.0) {balanced};
  \node[left,font=\small] at (0,0.5) {rich};
  \node at (5.4,-0.8) {(a)};
\end{tikzpicture}\hspace{1.2cm}%
\begin{tikzpicture}[x=0.5cm,y=1cm]
  \draw[-{Stealth}] (0,0) -- (11.2,0);
  \draw[dashed] (4,0) -- (4,1.85);
  \draw[dotted,thick] (6.5,0) -- (6.5,1.85);
  \node[below,font=\scriptsize] at (4,0) {$q$};
  \node[below,font=\scriptsize] at (6.5,0) {$v(D_i)$};
  \odc{1.35}{5.5}{10.5}{kolY}
  \odc{0.7}{2}{7}{kolY}
  \node[left,font=\small] at (0,1.35) {$\I(A_{i-1})$};
  \node[left,font=\small] at (0,0.7) {$\I(A_i)$};
  \node at (5.6,-0.8) {(b)};
\end{tikzpicture}
\caption{(a) The level of a set $S$ with respect to $q$: the interval $\I(S)$ lies entirely to the
left of $q$ (poor, $\pi=-1$), contains $q$ (balanced, $\pi=0$), or lies entirely to the right of
$q$ (rich, $\pi=1$). (b) Property~\ref{W2}: the intervals $\I(A_{i-1})$ and $\I(A_i)$ have the
common point $v(D_i)$. If $A_{i-1}$ is rich, then $v(A_i)\ge v(D_i)>q$, so $A_i$ cannot be poor;
the level changes by at most one in a single step.}
\label{fig:levels}
\end{figure}

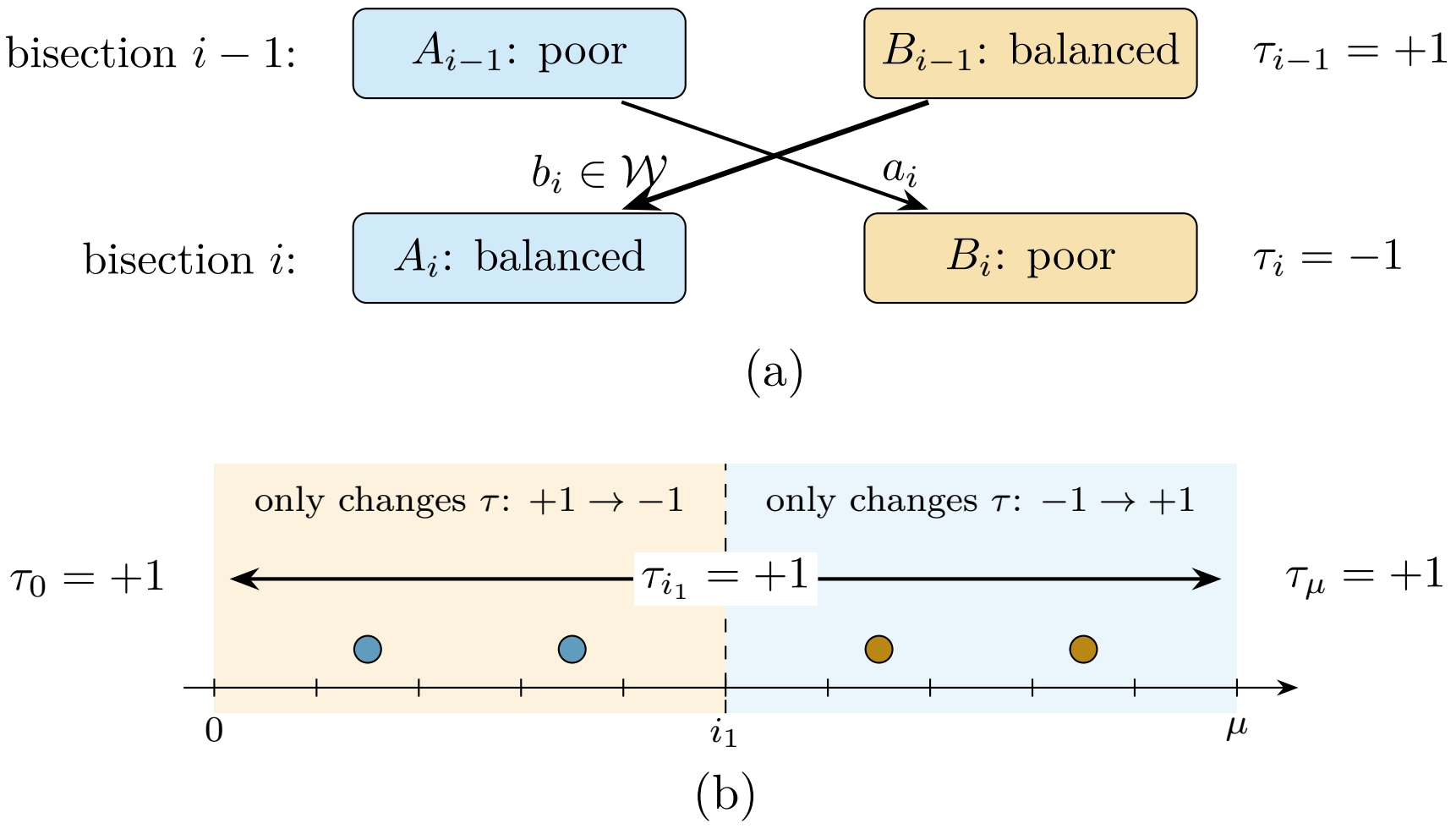
\begin{figure}[ht]
\centering
\begin{tikzpicture}[x=1cm,y=1cm,
    zb/.style={draw,rounded corners=3pt,minimum width=2.6cm,minimum height=0.7cm,font=\small}]
  \node[font=\small,anchor=east] at (-0.2,1.6) {bisection $i-1$:};
  \node[zb,fill=kolY!35] (A0) at (1.4,1.6) {$A_{i-1}$: poor};
  \node[zb,fill=kolZ!35] (B0) at (5.4,1.6) {$B_{i-1}$: balanced};
  \node[font=\small,anchor=west] at (7.0,1.6) {$\tau_{i-1}=+1$};
  \node[font=\small,anchor=east] at (-0.2,0) {bisection $i$:};
  \node[zb,fill=kolY!35] (A1) at (1.4,0) {$A_i$: balanced};
  \node[zb,fill=kolZ!35] (B1) at (5.4,0) {$B_i$: poor};
  \node[font=\small,anchor=west] at (7.0,0) {$\tau_i=-1$};
  \draw[-{Stealth},thick] (2.2,1.22) -- (4.6,0.38);
  \draw[-{Stealth},very thick,black] (4.6,1.22) -- (2.2,0.38);
  \node[font=\small,anchor=east] at (2.7,0.66) {$b_i\in\mathcal W$};
  \node[font=\small,anchor=west] at (4.1,0.66) {$a_i$};
  \node at (3.4,-0.9) {(a)};
\end{tikzpicture}

\bigskip
\begin{tikzpicture}[x=0.8cm,y=1cm]
  \fill[kolZ!15] (0,-0.2) rectangle (5,1.75);
  \fill[kolY!15] (5,-0.2) rectangle (10,1.75);
  \draw[-{Stealth}] (-0.3,0) -- (10.6,0);
  \foreach \x in {0,...,10} \draw (\x,-0.07) -- (\x,0.07);
  \node[below,font=\scriptsize] at (0,-0.1) {$0$};
  \node[below,font=\scriptsize] at (5,-0.1) {$i_1$};
  \node[below,font=\scriptsize] at (10,-0.1) {$\mu$};
  \draw[dashed] (5,-0.2) -- (5,1.75);
  \foreach \x in {1.5,3.5} \filldraw[fill=kolY!80!black] (\x,0.3) circle (3pt);
  \foreach \x in {6.5,8.5} \filldraw[fill=kolZ!80!black] (\x,0.3) circle (3pt);
  \node[font=\scriptsize] at (2.5,1.45) {only changes $\tau$: $+1\to-1$};
  \node[font=\scriptsize] at (7.5,1.45) {only changes $\tau$: $-1\to+1$};
  \node[font=\small,fill=white,inner sep=1.5pt] (T) at (5,0.85) {$\tau_{i_1}=+1$};
  \draw[-{Stealth},thick] (T.west) -- (0.15,0.85);
  \draw[-{Stealth},thick] (T.east) -- (9.85,0.85);
  \node[font=\small,anchor=east] at (-0.3,0.85) {$\tau_0=+1$};
  \node[font=\small,anchor=west] at (10.3,0.85) {$\tau_\mu=+1$};
  \node at (5,-0.85) {(b)};
\end{tikzpicture}
\caption{Case 2b of the proof of Lemma~\ref{lem:darboux}(b). (a) Property~\ref{W7}: when $\tau$
changes from $+1$ to $-1$, the levels pass from $(-1,0)$ to $(0,-1)$, so $A_{i-1}$ and $B_i$ are
poor, and the element $b_i$ moving to $A$ is large. (b) The conclusion when
$\mathcal W\subseteq A_{i_1}$: large elements $b_i$ move to $A$ at steps $i\le i_1$ (blue dots), large
elements $a_i$ move to $B$ at steps $i>i_1$ (orange dots). To the left of $i_1$ only changes of
$\tau$ from $+1$ to $-1$ are possible, to the right only from $-1$ to $+1$. Starting from
$\tau_{i_1}=+1$, the sign cannot change in either direction, so $\tau_0=\tau_\mu=+1$, contrary to
$\tau_\mu=-\tau_0$.}
\label{fig:ending}
\end{figure}

\begin{proof}[Proof of \textup{(b)}]
Fix $q\in[L,H]$. For a set $S\subseteq X$ define its \emph{level}
\[
\pi(S)=\begin{cases}
  -1, & \text{if } v(S)<q \quad(S \text{ is \emph{poor}}),\\
  \phantom{-}1, & \text{if } \lo(S)>q \quad(S \text{ is \emph{rich}}),\\
  \phantom{-}0, & \text{if } q\in\I(S) \quad(S \text{ is \emph{balanced}});
\end{cases}
\]
this is well defined since $\lo(S)\le v(S)$ (Figure~\ref{fig:levels}(a)). The bisection $i$ is a
\emph{hit} if both its halves are balanced, i.e., if $\alpha_i\le q\le\omega_i$; we have to show that
a hit exists. Since $q\ge L$, there is $i_0$ with $\alpha_{i_0}\le q$, so \emph{no half of the
bisection $i_0$ is rich}; since $q\le H$, there is $i_1$ with $\omega_{i_1}\ge q$, so \emph{no half of
the bisection $i_1$ is poor}. Let $r=v(X)$.
\begin{enumerate}[leftmargin=*,label=\W{\arabic*}]
\item\label{W1} \emph{Monotonicity.} If $v(S)\le v(S')$ and $\lo(S)\le\lo(S')$, then
  $\pi(S)\le\pi(S')$. Indeed, if $\pi(S)=1$ then $\lo(S')\ge\lo(S)>q$, and if $\pi(S)=0$ then
  $v(S')\ge v(S)\ge q$.
\item\label{W2} \emph{No jumps:} $|\pi(A_i)-\pi(A_{i-1})|\le1$ and $|\pi(B_i)-\pi(B_{i-1})|\le1$.
  Indeed, if $A_{i-1}$ is rich, then by \eqref{eq:common} $v(A_i)\ge v(D_i)\ge\lo(A_{i-1})>q$, so
  $A_i$ is not poor; if $A_{i-1}$ is poor, then $\lo(A_i)\le v(D_i)\le v(A_{i-1})<q$, so $A_i$ is not
  rich. The same argument with $E_i$ works for the halves $B$ (Figure~\ref{fig:levels}(b)).
\item\label{W3} \emph{Opposite directions.} If $v(b_i)\ge v(a_i)$, then $\pi(A_i)\ge\pi(A_{i-1})$
  and $\pi(B_i)\le\pi(B_{i-1})$; if $v(b_i)\le v(a_i)$, the inequalities are reversed. This follows
  from Lemma~\ref{lem:intervals}(c) and \ref{W1}. In particular, if $\pi(A_i)>\pi(A_{i-1})$ then
  $v(b_i)>v(a_i)$, and the levels of the two halves cannot change in the same direction in one step.
\end{enumerate}

\smallskip\noindent\textbf{Case 1: $r\le2q$.} The halves of the bisection $i_1$ have values at
least $q$ and total value $r\le2q$; hence both have value exactly $q$, so $\lo\le v=q$ and both are
balanced. The bisection $i_1$ is a hit.

\smallskip\noindent\textbf{Case 2: $r>2q$.} Let $\delta=r-2q>0$. An element $x\in X$ is
\emph{large} if $v(x)>\delta$; let $\mathcal W$ be the set of large elements.
\begin{enumerate}[leftmargin=*,label=\W{\arabic*},start=4]
\item\label{W4} No bisection has two poor halves, since $v(A_i)+v(B_i)=r>2q$.
\item\label{W5} If a bisection has no poor half, then its rich half (if any) contains no large
  element. Indeed, if $S$ is a rich half and $S'$ the other one, then $v(S)=r-v(S')\le r-q$ and
  $\lo(S)>q$, so $\M(S)=v(S)-\lo(S)<r-2q=\delta$.
\item\label{W6} If $A_{i-1}$ and $B_i$ are poor, then $b_i$ is large; if $B_{i-1}$ and $A_i$ are
  poor, then $a_i$ is large. Indeed, in the first case $v(A_i)=r-v(B_i)>r-q$, so by \eqref{eq:step}
  $v(b_i)\ge v(b_i)-v(a_i)=v(A_i)-v(A_{i-1})>(r-q)-q=\delta$; the second case is symmetric.
\end{enumerate}

\smallskip\noindent\emph{Case 2a: $\mathcal W=\emptyset$.} If the bisection $i_0$ is not a hit,
one of its halves, $S$, is poor and the other one, $S'$, is not rich. Then $\lo(S')\le q$ and
$v(S')=r-v(S)>r-q$, so $\M(S')=v(S')-\lo(S')>r-2q=\delta$, i.e., $S'$ contains a large element, a
contradiction. Thus the bisection $i_0$ is a hit.

\smallskip\noindent\emph{Case 2b: $\mathcal W\ne\emptyset$.} Suppose that no bisection is a hit,
and let $\tau_i=\sgn\bigl(\pi(B_i)-\pi(A_i)\bigr)$. Then $\tau_i\ne0$ for all $i$: levels $(0,0)$
would mean a hit, $(-1,-1)$ is excluded by \ref{W4}, and if the levels are $(1,1)$, the bisection
has no poor half, so by \ref{W5} neither half contains a large element, although the halves cover
$X$ and $\mathcal W\neq\emptyset$. Moreover $\tau_\mu=-\tau_0$, since $(A_\mu,B_\mu)=(B_0,A_0)$.

\begin{enumerate}[leftmargin=*,label=\W{\arabic*},start=7]
\item\label{W7} \emph{If $\tau_{i-1}=1$ and $\tau_i=-1$, then $b_i$ is large. If $\tau_{i-1}=-1$ and
  $\tau_i=1$, then $a_i$ is large.}

  Let $x=\pi(A_{i-1})$, $y=\pi(B_{i-1})$, $x'=\pi(A_i)$, $y'=\pi(B_i)$. By assumption $y-x\ge1$ and
  $x'-y'\ge1$, so $(x'-x)+(y-y')\ge2$. By \ref{W2} both terms are at most $1$, hence $x'=x+1$,
  $y'=y-1$ and $y=x+1$; thus $x\in\{-1,0\}$ and $y'=x$.
  \begin{itemize}[leftmargin=*]
  \item If $x=0$, the levels pass from $(0,1)$ to $(1,0)$, so the bisections $i-1$ and $i$ have no
    poor halves. By \ref{W5}, $B_{i-1}$ (rich) contains no large element, i.e.,
    $\mathcal W\subseteq A_{i-1}$; similarly $A_i$ is rich, so $\mathcal W\subseteq B_i$. As
    $A_{i-1}\cap B_i=\{a_i\}$, we get $\mathcal W=\{a_i\}$. But $x'>x$, so by \ref{W3}
    $v(b_i)>v(a_i)>\delta$, i.e., $b_i\in\mathcal W$ and $b_i\ne a_i$, a contradiction.
  \item Hence $x=-1$: $A_{i-1}$ and $B_i$ are poor, and by \ref{W6} the element $b_i$ is large
    (Figure~\ref{fig:ending}(a)).
  \end{itemize}
  The second statement follows from the first one applied to the flipping sequence $(B_i,A_i)$:
  exchanging the roles of $A$ and $B$ changes the sign of $\tau$ and exchanges $a_i$ with $b_i$.
\end{enumerate}

\emph{Conclusion.} The bisection $i_1$ has no poor half and is not a hit, so it has a rich half,
which by \ref{W5} contains no large element. The other half therefore contains the whole set
$\mathcal W\ne\emptyset$, so by \ref{W5} it is not rich; it is not poor either, so it is balanced.
Exchanging the roles of $A$ and $B$ if necessary, we may assume that the balanced half is
$A_{i_1}$; then $\tau_{i_1}=1$ and $\mathcal W\subseteq A_{i_1}$. Since every element changes sides
exactly once, this means:
\begin{itemize}[leftmargin=*]
\item if $b_i$ is large, then $i\le i_1$ (the element $b_i\in B_0$ has moved to $A$ by time $i_1$);
\item if $a_i$ is large, then $i>i_1$ (the element $a_i\in A_0$ has not yet moved to $B$ at time
  $i_1$).
\end{itemize}
By \ref{W7}, a change of $\tau$ from $1$ to $-1$ at step $i$ needs a large $b_i$, so it can only
happen for $i\le i_1$, and a change from $-1$ to $1$ needs a large $a_i$, so it can only happen
for $i>i_1$ (Figure~\ref{fig:ending}(b)). As $\tau_{i_1}=1$, the sign of $\tau$ cannot change after
time $i_1$, since this would first require a change from $1$ to $-1$; thus $\tau_\mu=1$. It cannot
change before time $i_1$ either: if $\tau_j=-1$ for some $j<i_1$, the return to $\tau_{i_1}=1$ would
require a change from $-1$ to $1$ at a step $\le i_1$. Hence $\tau_0=1=\tau_\mu$, contrary to
$\tau_\mu=-\tau_0$.
\end{proof}

\subsection{Segments and the Shift Lemma}
\begin{figure}[ht]
\centering
\begin{tikzpicture}[x=0.5cm,y=0.5cm]
  \foreach \i in {0,...,7} \draw (\i,0) rectangle ++(1,1);
  \node[font=\scriptsize,above] at (0.5,1) {$p$};
  \node[font=\scriptsize,above] at (7.5,1) {$p+2m-1$};
  \node[left,font=\small] at (-0.1,0.5) {$P$};
  \foreach \g in {0,...,4}{
    \draw[thick,|-|] (\g+0.08,-0.55-0.75*\g) -- (\g+3.92,-0.55-0.75*\g);
    \node[left,font=\scriptsize] at (\g,-0.55-0.75*\g) {$W_{P,\g}$};
  }
  \node at (4,-4.7) {(a)};
\end{tikzpicture}\hspace{1cm}%
\begin{tikzpicture}[x=0.5cm,y=0.5cm]
  \foreach \i in {0,...,8} \node[font=\scriptsize] at (\i+0.5,1.4) {$\i$};
  \foreach \i/\k in {0/cE,1/kolX,2/kolZ,3/kolZ,4/kolZ,5/kolZ,6/kolX,7/kolX}
    \filldraw[fill=\k,draw=black!35] (\i,0) rectangle ++(1,1);
  \foreach \i/\k in {1/kolX,2/kolZ,3/kolZ,4/kolZ,5/kolZ,6/kolX,7/kolX,8/cE}
    \filldraw[fill=\k,draw=black!35] (\i,-2) rectangle ++(1,1);
  \draw (0,0) rectangle (8,1) (2,0) rectangle (6,1) (1,0) -- (1,1) (7,0) -- (7,1);
  \draw (1,-2) rectangle (9,-1) (2,-2) rectangle (6,-1) (8,-2) -- (8,-1) (7,-2) -- (7,-1);
  \node[fill=kolZ,inner sep=1pt] at (4,0.5) {$Z_j$};
  \node[fill=kolZ,inner sep=1pt] at (4,-1.5) {$Z_j$};
  \node[left,font=\small] at (-0.1,0.5) {$P$};
  \node[left,font=\small] at (0.9,-1.5) {$P+1$};
  \node[right,font=\small] at (9.4,0.5) {$P\setminus Z_j=Q_j+0$};
  \node[right,font=\small] at (9.4,-1.5) {$(P+1)\setminus Z_j=Q_j+2m$};
  \node at (7.5,-3.2) {(b)};
\end{tikzpicture}
\caption{(a) The windows $W_{P,0},\dots,W_{P,m}$ of a segment $P$ for $m=4$; the windows $W_{P,0}$
and $W_{P,m}$ are complementary in $P$. (b) The proof of the Shift Lemma~\ref{lem:shift} for $m=4$
and $j=2$ (indices $0,\dots,2m$): the window $Z_j$ (orange) is common to $P$ and $P+1$, and its
complements $Q_j+0$ and $Q_j+2m$ differ only in the yellow element; the set $Q_j$ is grey.}
\label{fig:windows}
\end{figure}
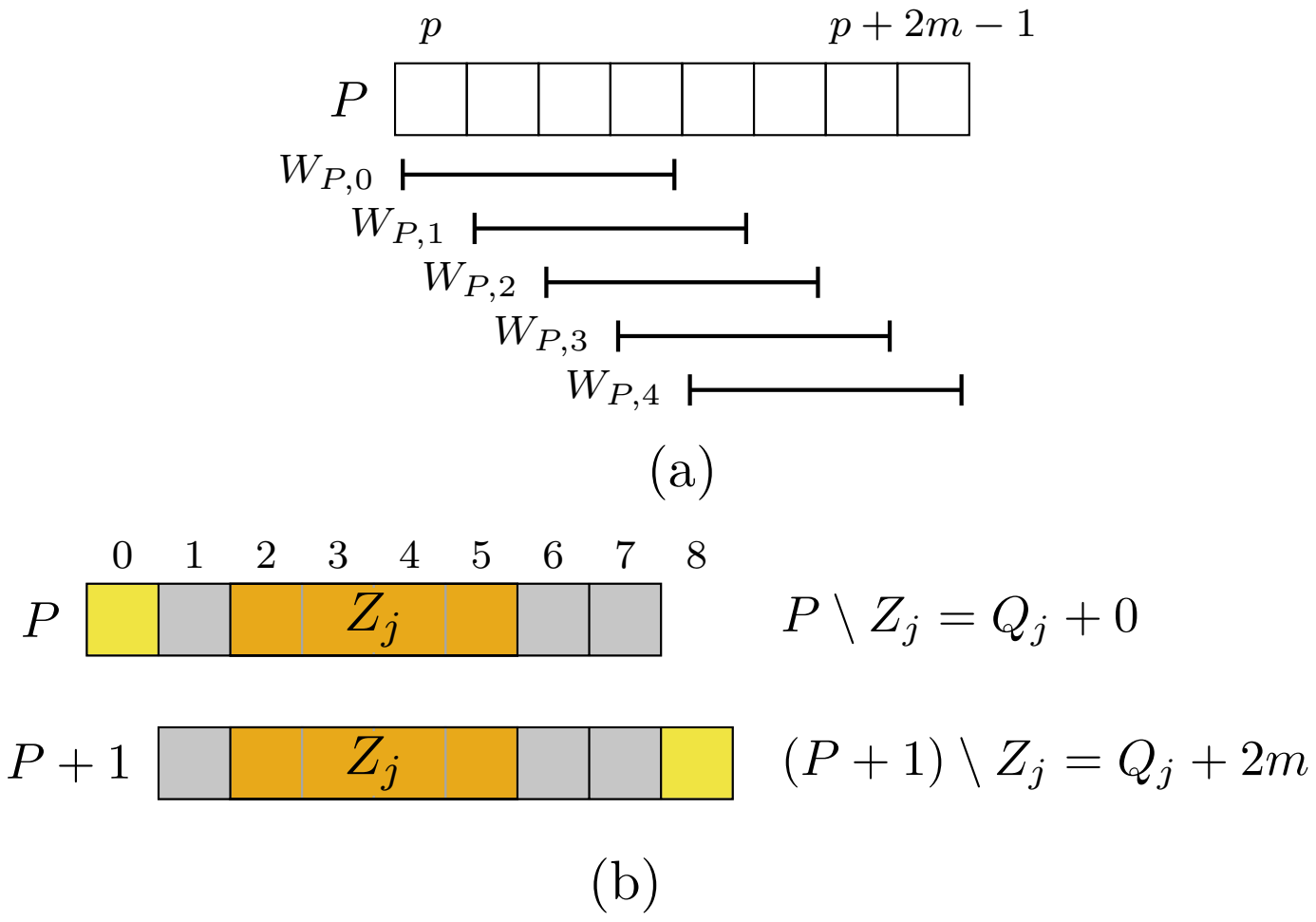

We apply Lemma~\ref{lem:darboux} to the windows of pieces of a longer
sequence. Let $c$ be a sequence of non-negative numbers indexed by $\Z_{N}$ (the notation
$v,\M,\lo,\I$ now refers to $c$). A \emph{segment} is a set $P=\{p,p+1,\dots,p+2m-1\}$ of $2m\le N$
consecutive indices, and its \emph{windows} are the sets $W_{P,g}=\{p+g,\dots,p+g+m-1\}$,
$0\le g\le m$ (Figure~\ref{fig:windows}(a)). Put
\[
H(P)=\max_{0\le g\le m}\min\bigl\{v(W_{P,g}),\,v(P\setminus W_{P,g})\bigr\},\quad
L(P)=\min_{0\le g\le m}\max\bigl\{\lo(W_{P,g}),\,\lo(P\setminus W_{P,g})\bigr\}.
\]
We write $P+1$ for the segment $\{p+1,\dots,p+2m\}$; it arises from $P$ by deleting the first
index and appending the index $p+2m$, whose value is arbitrary.

\begin{corollary}\label{cor:segments}
For every segment $P$:
\textup{(a)} $L(P)\le H(P)$;
\textup{(b)} for every $q\in[L(P),H(P)]$ there is a window $W$ of $P$ with
$q\in\I(W)\cap\I(P\setminus W)$.
\end{corollary}

\begin{proof}
Since $2m\le N$, the indices $p,\dots,p+2m-1$ are distinct. By Example~\ref{ex:windows}, the
bisections $(W_{P,g},P\setminus W_{P,g})$, $g=0,\dots,m$, form a flipping sequence, and $L(P)$ and
$H(P)$ are its numbers $L$ and $H$. Lemma~\ref{lem:darboux} applies.
\end{proof}

\begin{lemma}[Shift Lemma]\label{lem:shift}
If $N\ge2m+1$, then for every segment $P$
\[
L(P+1)\le H(P)\qquad\text{and}\qquad L(P)\le H(P+1).
\]
\end{lemma}

In other words, deleting the first term of a segment and appending an arbitrary new term at its
end cannot ``separate'' the intervals: $[L(P),H(P)]$ and $[L(P+1),H(P+1)]$ always intersect.

\begin{proof}
Without loss of generality $P=\{0,\dots,2m-1\}$ and $P+1=\{1,\dots,2m\}$; as $N\ge2m+1$, the indices
$0,1,\dots,2m$ are distinct. For $j\in\{1,\dots,m\}$ let
\[
Z_j=\{j,\dots,j+m-1\},\qquad Q_j=\{1,\dots,j-1\}\cup\{j+m,\dots,2m-1\}\quad(m-1\text{ indices}).
\]
The set $Z_j$ is a window of both $P$ ($Z_j=W_{P,j}$) and $P+1$ ($Z_j=W_{P+1,j-1}$), and
$P\setminus Z_j=Q_j+0$, $(P+1)\setminus Z_j=Q_j+2m$ (Figure~\ref{fig:windows}(b)). Suppose that $L(P+1)>H(P)$ and take $s$ with
$H(P)<s<L(P+1)$. By the definitions, for every $j$,
\[
\min\{v(Z_j),v(Q_j+0)\}\le H(P)<s,\qquad \max\{\lo(Z_j),\lo(Q_j+2m)\}\ge L(P+1)>s.
\]
If instead $L(P)>H(P+1)$ and $H(P+1)<s<L(P)$, then analogously
$\max\{\lo(Z_j),\lo(Q_j+0)\}>s$ and $\min\{v(Z_j),v(Q_j+2m)\}<s$. In both cases there are
$x,y\in\{0,2m\}$ such that for every $j$:
\[
\textup{(A)}\ \ v(Z_j)<s\ \text{ or }\ v(Q_j+x)<s,\qquad
\textup{(B)}\ \ \lo(Z_j)>s\ \text{ or }\ \lo(Q_j+y)>s.
\]
\emph{Every $j$ is of exactly one of the types}
\[
\text{(T1)}\ \ v(Z_j)<s<v(Q_j),\qquad\qquad \text{(T2)}\ \ v(Q_j)<s<\lo(Z_j).
\]
Indeed, if $v(Z_j)<s$, then $\lo(Z_j)<s$, so by (B) and Lemma~\ref{lem:intervals}(b)
$v(Q_j)\ge\lo(Q_j+y)>s$: type (T1). If $v(Z_j)\ge s$, then by (A) $v(Q_j)\le v(Q_j+x)<s$, so
$\lo(Q_j+y)\le v(Q_j)<s$ and by (B) $\lo(Z_j)>s$: type (T2). The types exclude each other because
$\lo(Z_j)\le v(Z_j)$.

\emph{The types of $j=1$ and $j=m$ differ.} By definition $Z_1=Q_m+m$ and $Z_m=Q_1+m$. If both were of
type (T1), then $v(Q_m)\le v(Z_1)<s<v(Q_m)$; if both were of type (T2), then
$s<\lo(Z_m)\le v(Q_1)<s$ (Lemma~\ref{lem:intervals}(b)). (For $m=1$ this is already a
contradiction, since $j=1=m$.)

\emph{Contradiction.} So there is $j\in\{1,\dots,m-1\}$ such that $j$ and $j+1$ are of different
types. The sets $Z_j$ and $Z_{j+1}$ differ by exchanging one element, so for $D=Z_j\cap Z_{j+1}$ we
have $v(D)\in\I(Z_j)\cap\I(Z_{j+1})$. If $j$ is of type (T1) and $j+1$ of type (T2), then
$v(D)\le v(Z_j)<s<\lo(Z_{j+1})\le v(D)$; otherwise $s<\lo(Z_j)\le v(D)\le v(Z_{j+1})<s$. Both are
impossible.
\end{proof}

\subsection{\texorpdfstring{Proof of Theorem~\ref{thm:three}}{Proof of Theorem 5.1}}
We return to $a_0,\dots,a_{n-1}$, $n=3m$, with indices in $\Z_n$. For $p\in\Z_n$ and $0\le g\le m$
let
\[
Y_p=\arc{p}{p+m},\qquad K_p=\arc{p+m}{p+3m},\qquad Z_{p,g}=\arc{p+m+g}{p+2m+g}\subseteq K_p
\]
(see Figure~\ref{fig:circle}). The set $K_p=\Z_n\setminus Y_p$ is a segment of $2m$ consecutive
indices (with $N=n$), and the arcs $Z_{p,g}=W_{K_p,g}$ are its windows. Let $H_p=H(K_p)$ and
$L_p=L(K_p)$. By Corollary~\ref{cor:segments}, $L_p\le H_p$, and for every $q\in[L_p,H_p]$ there is
$g\in\{0,\dots,m\}$ with $q\in\I(Z_{p,g})\cap\I(K_p\setminus Z_{p,g})$.

\begin{figure}[ht]
\centering
\begin{tikzpicture}[x=0.45cm,y=1cm]
  \draw[-{Stealth}] (0,0) -- (9.6,0);
  \odc{1.0}{5.8}{9}{kolY}
  \odc{0.5}{0.6}{3.4}{kolJ}
  \node[font=\scriptsize,below] at (3.4,0) {$H_p$};
  \node[font=\scriptsize,below] at (5.8,0) {$\lo(Y_p)$};
  \draw[densely dotted] (3.4,0) -- (3.4,0.5) (5.8,0) -- (5.8,1.0);
  \node at (4.8,-0.75) {\small (a) $p$ too large};
\end{tikzpicture}\hspace{0.6cm}%
\begin{tikzpicture}[x=0.45cm,y=1cm]
  \draw[-{Stealth}] (0,0) -- (9.6,0);
  \odc{1.0}{0.6}{3.2}{kolY}
  \odc{0.5}{5.6}{9}{kolJ}
  \node[font=\scriptsize,below] at (3.2,0) {$v(Y_p)$};
  \node[font=\scriptsize,below] at (5.6,0) {$L_p$};
  \draw[densely dotted] (3.2,0) -- (3.2,1.0) (5.6,0) -- (5.6,0.5);
  \node at (4.8,-0.75) {\small (b) $p$ too small};
\end{tikzpicture}\hspace{0.6cm}%
\begin{tikzpicture}[x=0.45cm,y=1cm]
  \draw[-{Stealth}] (0,0) -- (9.6,0);
  \odc{1.0}{3.5}{7.5}{kolY}
  \odc{0.5}{1.5}{5.5}{kolJ}
  \draw[dashed] (3.5,0) -- (3.5,1.3);
  \node[font=\scriptsize,below] at (3.5,0) {$q$};
  \node at (4.8,-0.75) {\small (c) $p$ good};
\end{tikzpicture}
\caption{The position of the interval $\I(Y_p)$ (blue) relative to the interval $[L_p,H_p]$
(green) of levels attainable by the splittings of the rest $K_p$. The index $p$ is good when the two
intervals meet; then $q=\max\{\lo(Y_p),L_p\}$ is a common level of all three sets
(Lemma~\ref{lem:good}).}
\label{fig:good}
\end{figure}
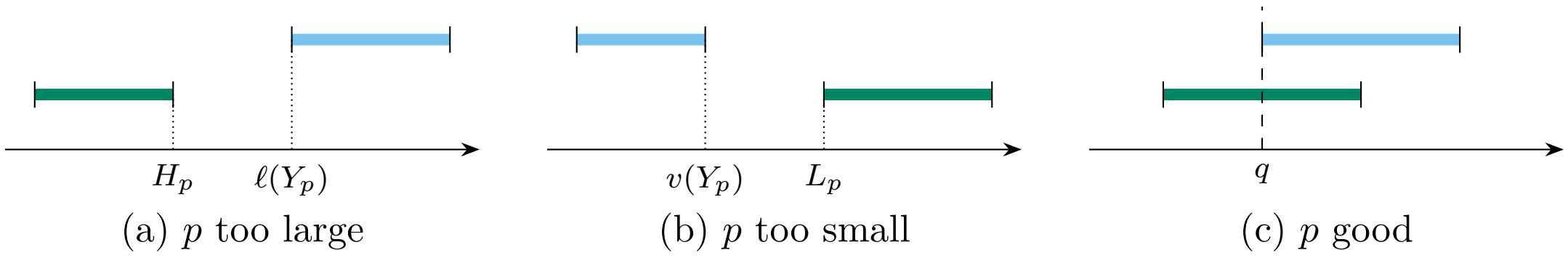

\begin{definition}
An index $p\in\Z_n$ is \emph{too large} if $\lo(Y_p)>H_p$, \emph{too small} if $v(Y_p)<L_p$, and
\emph{good} if it is neither too large nor too small (Figure~\ref{fig:good}).
\end{definition}

\begin{lemma}\label{lem:good}
If $p$ is good, then for some $g$ the sets $Y_p$, $Z=Z_{p,g}$, $X=K_p\setminus Z$ (each of size
$m$) are EF1.
\end{lemma}

\begin{proof}
We have $\lo(Y_p)\le v(Y_p)$, $L_p\le H_p$, and, as $p$ is good, $\lo(Y_p)\le H_p$ and
$L_p\le v(Y_p)$. So $q:=\max\{\lo(Y_p),L_p\}\le\min\{v(Y_p),H_p\}$, i.e.,
$q\in\I(Y_p)\cap[L_p,H_p]$. For a suitable $g$ we have $q\in\I(Z)\cap\I(X)$, hence
$q\in\I(Y_p)\cap\I(Z)\cap\I(X)$, and Lemma~\ref{lem:intervals}(a) applies.
\end{proof}

\begin{lemma}\label{lem:triples}
For every $p$, among $p,p+m,p+2m$ there is an index which is not too large and an index which is
not too small.
\end{lemma}

\begin{proof}
The arcs $Y_p,Y_{p+m},Y_{p+2m}$ partition the circle, and $K_p=Y_{p+m}\cup Y_{p+2m}$ with
$Z_{p,0}=Y_{p+m}$. Hence $H_p\ge\min\{v(Y_{p+m}),v(Y_{p+2m})\}$ and
$L_p\le\max\{\lo(Y_{p+m}),\lo(Y_{p+2m})\}$, and similarly for $p+m$ and $p+2m$. If all three were
too large, then for $t$ with the smallest $v(Y_t)$ we would get
$\lo(Y_t)>H_t\ge\min\{v(Y_{t+m}),v(Y_{t+2m})\}\ge v(Y_t)\ge\lo(Y_t)$. If all three were too small,
then for $t$ with the largest $\lo(Y_t)$ we would get
$v(Y_t)<L_t\le\max\{\lo(Y_{t+m}),\lo(Y_{t+2m})\}\le\lo(Y_t)\le v(Y_t)$.
\end{proof}

\begin{lemma}\label{lem:neighbours}
There is no $p$ such that \textup{(i)} $p$ is too large and $p+1$ is too small, or
\textup{(ii)} $p$ is too small and $p+1$ is too large.
\end{lemma}

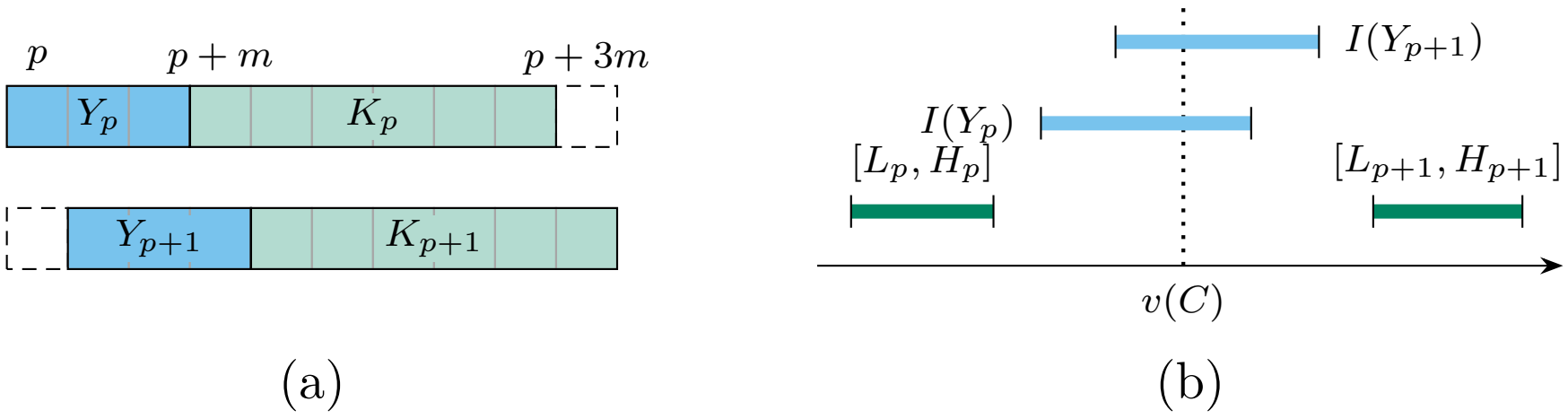
\begin{figure}[ht]
\centering
\begin{tikzpicture}[x=0.45cm,y=0.45cm]
  \node[font=\scriptsize] at (0.5,1.45) {$p$};
  \node[font=\scriptsize] at (3.5,1.45) {$p+m$};
  \node[font=\scriptsize] at (9.5,1.45) {$p+3m$};
  \foreach \i in {0,1,2} \filldraw[fill=kolY,draw=black!35] (\i,0) rectangle ++(1,1);
  \foreach \i in {3,...,8} \filldraw[fill=kolJ!30,draw=black!35] (\i,0) rectangle ++(1,1);
  \draw (0,0) rectangle (3,1) (3,0) rectangle (9,1);
  \draw[densely dashed] (9,0) rectangle ++(1,1);
  \draw[densely dashed] (0,-2) rectangle ++(1,1);
  \foreach \i in {1,2,3} \filldraw[fill=kolY,draw=black!35] (\i,-2) rectangle ++(1,1);
  \foreach \i in {4,...,9} \filldraw[fill=kolJ!30,draw=black!35] (\i,-2) rectangle ++(1,1);
  \draw (1,-2) rectangle (4,-1) (4,-2) rectangle (10,-1);
  \node[font=\scriptsize,fill=kolY,inner sep=1pt] at (1.5,0.5) {$Y_p$};
  \node[font=\scriptsize,fill=kolJ!30,inner sep=1pt] at (6,0.5) {$K_p$};
  \node[font=\scriptsize,fill=kolY,inner sep=1pt] at (2.5,-1.5) {$Y_{p+1}$};
  \node[font=\scriptsize,fill=kolJ!30,inner sep=1pt] at (7,-1.5) {$K_{p+1}$};
  \node at (5,-3.9) {(a)};
\end{tikzpicture}\hspace{1.1cm}%
\begin{tikzpicture}[x=0.5cm,y=1cm]
  \draw[-{Stealth}] (0,0) -- (11,0);
  \draw[dotted,thick] (5.4,0) -- (5.4,1.95);
  \node[below,font=\scriptsize] at (5.4,0) {$v(C)$};
  \odc{0.4}{0.5}{2.6}{kolJ}
  \odc{1.05}{3.3}{6.4}{kolY}
  \odc{1.65}{4.4}{7.4}{kolY}
  \odc{0.4}{8.2}{10.4}{kolJ}
  \node[above,font=\scriptsize] at (1.55,0.48) {$[L_p,H_p]$};
  \node[left,font=\scriptsize] at (3.2,1.05) {$\I(Y_p)$};
  \node[right,font=\scriptsize] at (7.5,1.65) {$\I(Y_{p+1})$};
  \node[above,font=\scriptsize] at (9.3,0.48) {$[L_{p+1},H_{p+1}]$};
  \node at (5.5,-0.88) {(b)};
\end{tikzpicture}
\caption{(a) The arcs $Y_p$, $Y_{p+1}$ and the segments $K_p$, $K_{p+1}=K_p+1$ for $m=3$ (position
$p+3m$ is $p$); the common part of the arcs is $C=\arc{p+1}{p+m}$. (b) Case (i) of
Lemma~\ref{lem:neighbours}: both $\I(Y_p)$ and $\I(Y_{p+1})$ contain $v(C)$, so if $p$ were too large
and $p+1$ too small, the intervals $[L_p,H_p]$ and $[L_{p+1},H_{p+1}]$ would lie on opposite sides of
$v(C)$, contrary to the Shift Lemma~\ref{lem:shift}.}
\label{fig:neighbours}
\end{figure}

\begin{proof}
Let $C=Y_p\cap Y_{p+1}=\arc{p+1}{p+m}$. As $Y_p=C+p$ and $Y_{p+1}=C+(p+m)$,
Lemma~\ref{lem:intervals}(b) gives $\lo(Y_p),\lo(Y_{p+1})\le v(C)\le v(Y_p),v(Y_{p+1})$. Moreover
$K_{p+1}=K_p+1$ (the segment $K_p$ loses its first index $p+m$ and gains the index $p+3m=p$ at its
end), and $n=3m\ge2m+1$. In case (i) we would have
$H(K_p)<\lo(Y_p)\le v(C)\le v(Y_{p+1})<L(K_{p+1})$, contrary to $L(K_p+1)\le H(K_p)$ in the Shift
Lemma~\ref{lem:shift}. In case (ii) we would have
$L(K_p)>v(Y_p)\ge v(C)\ge\lo(Y_{p+1})>H(K_{p+1})$, contrary to $L(K_p)\le H(K_p+1)$; see
Figure~\ref{fig:neighbours}.
\end{proof}

\begin{proof}[Proof of Theorem~\ref{thm:three}]
It suffices to find a good index $p$: then Lemma~\ref{lem:good} gives arcs $Y_p$ and $Z$ of length
$m$ such that $Y_p,Z,X$ are EF1, and these sets are realized with four cuts
(Section~\ref{sec:circle}).
Suppose that no index is good. By Lemma~\ref{lem:triples} there is an index $t_1$ which is not too
large (hence too small) and an index $t_2$ which is not too small. Walking along
$t_1,t_1+1,t_1+2,\dots$ we reach $t_2$; let $t$ be the first index on the way which is not too
small. Then $t-1$ is too small and $t$, being not good and not too small, is too large. This
contradicts Lemma~\ref{lem:neighbours}(ii) for $p=t-1$.
\end{proof}

\subsection{Remarks}

\begin{remark}[Constructiveness]
The proof of Theorem~\ref{thm:three} is an algorithm: for every $p$ compute $L_p$ and $H_p$, find a
good index $p$, put $q=\max\{\lo(Y_p),L_p\}$ and find a window $Z_{p,g}$ with
$q\in\I(Z_{p,g})\cap\I(K_p\setminus Z_{p,g})$. A straightforward implementation takes $O(n^3)$
operations. The resulting partition has the form ``two arcs and the rest'' on the circle, which
on the line gives blocks of one of the patterns $X\,|\,Y\,|\,X\,|\,Z\,|\,X$ or
$Z\,|\,X\,|\,Y\,|\,X\,|\,Z$ (up to names and empty blocks).
\end{remark}

\begin{remark}[The window has to be chosen adaptively]
A natural idea---choose an arc $Y$ of length $m$ whose EF1 interval contains one third of the total
sum $\Sigma=\sum_ia_i$, and then split the rest---fails. In Example~\ref{ex:1} we have $\Sigma/3=42$,
and the only arcs of length $2$ with $42\in\I(Y)$ are $\{a_3,a_4\}=(20,100)$ and
$\{a_4,a_5\}=(100,5)$. In the first case each of the remaining two-element sets has sum at most
$6<20=\lo(Y)$; in the second case the set not containing $a_3=20$ has sum at most $1<5=\lo(Y)$. In
both cases EF1 is impossible. This is why the ``target'' for the window $Y_p$ in the proof is not
fixed in advance, but is the interval $[L_p,H_p]$ determined by the rest of the sequence.
\end{remark}

\begin{remark}[Number of terms not divisible by $t$]\label{rem:notdiv}
If $3\nmid n$, equal sizes are impossible. For $n\equiv2\pmod3$ we may append a term $a_n=0$, apply
Theorem~\ref{thm:three} to $n+1$ terms and delete the added term from its set: the number of cuts
does not increase and, since the terms are non-negative, the sums and the largest terms of the
sets (and hence EF1) do not change. We obtain sizes $\lceil n/3\rceil,\lceil n/3\rceil,\lfloor
n/3\rfloor$. For $n\equiv1\pmod3$ the same trick (with two zeros) gives sizes differing by at most
$2$; achieving a difference of at most $1$ in this case would require a separate argument.
\end{remark}

\section{Concluding remarks and open problems}\label{sec:concluding}

\subsection{Four and more thieves, one colour}
The method of Section~\ref{sec:more} goes beyond three thieves. Combining the Shift
Lemma~\ref{lem:shift} with Corollary~\ref{cor:segments} for two complementary halves of the
circle, we can prove that six cuts suffice for four thieves and one colour, which is optimal by
Theorem~\ref{thm:lower}. For an arbitrary number $t$ of thieves one may iterate the proof of
Theorem~\ref{thm:three}: cut out an arc of $m$ beads, glue the rest of the circle and repeat. We
can show that this approach gives a fair EF1 splitting with the optimal number $2(t-1)$ of cuts
for every $t$, that is, Conjecture~\ref{conj:main} for $k=1$, provided that a suitable analogue of
the discrete Darboux property (Lemma~\ref{lem:darboux}) holds for the partitions of the circle
produced in this way. Roughly speaking, it says that the common levels of the EF1 intervals of all
blocks, over all such partitions, have no gaps. This property is supported by computer
experiments. We plan to return to these questions in a subsequent paper.

\subsection{More thieves and more colours}
For $t\ge3$ thieves and $k\ge2$ colours Conjecture~\ref{conj:main} remains open. We
tested it by computing the least number of cuts of a fair EF1 $t$-splitting by exhaustive search
over all splittings, for random necklaces and valuations (uniform small integers, $0/1$ values,
powers of two, and values with a few very heavy beads), with both random and ``blocky''
colourings. For $t=3$ and $k=2$ we examined $3800$ instances with colour counts $(3,6)$, $(6,6)$
and $(3,9)$; for $t=3$, $k=3$, $300$ instances with counts $(3,3,6)$; for $t=4$, $k=2$, $1650$
instances with counts $(4,4)$ and $(4,8)$. The bound $(t-1)(k+1)$ was never exceeded, and for $t=3$
it was attained ($6$ cuts for $k=2$, $8$ cuts for $k=3$), in accordance with
Theorem~\ref{thm:lower}.

It is natural to try the method of Section~\ref{sec:two} for $t\ge3$ thieves, using Alon's
continuous theorem~\cite{A} for the $k+1$ measures. Rounding by moving cut points still works (a
fractional bead may be given to any thief which owns a part of it of positive measure),
but the exchange argument does not, and a rounding which is best in any natural sense need not be
EF1. For instance, let $t=3$, let two beads of the same colour, of values $4$ and $0$, be shared
equally by the first two thieves, and let the third thief own beads of value $1$ of total value
$3=V/3$. Both roundings leave one of the first two thieves with value $1$, and the third thief envies
this thief even after removing one bead ($3-1>1$). Some additional freedom, for instance in the
choice of the continuous splitting, seems necessary.

\begin{question}
Is it true that for every $t$ and $k$ there is a fair EF1 $t$-splitting with
$(t-1)(k+1)+C_t$ cuts, for some $C_t$ depending only on $t$? Is there a fair $t$-splitting with
$(t-1)(k+1)$ cuts in which the values satisfy a weaker approximate fairness, such as
$|v(B_i)-v(B_j)|\le c_t\max_x v(x)$?
\end{question}

The second part is related to the ``consensus up to $c$ goods'' guarantees of Dupré la Tour and
Igarashi~\cite{DI}, obtained from the equicardinal necklace splitting theorem of Jojić, Panina and
Živaljević~\cite{JPZ} when $t$ is a prime power; note, however, that in our problem the
cardinality constraints have to be satisfied exactly, for every colour separately.

\subsection{Different valuations}
Corollary~\ref{cor:cutchoose} settles the case of two thieves with different valuations. For
$t\ge3$ thieves with different additive valuations, the continuous analogue requires
$(t-1)(k+t)$ cuts (one measure per colour and per thief).

\begin{question}
Let $t\ge3$ thieves have different additive valuations of the beads. Is there a fair splitting of
the necklace with $(t-1)(k+t)$ cuts (or with $(t-1)(k+1)$ cuts) and an assignment of the bundles
which is EF1 for every thief?
\end{question}

Without the colour constraints, connected EF1 allocations exist for any number of agents with
monotone valuations~\cite{Igarashi,BCFIMPVZ}; with exact envy-freeness, discrete necklaces usually
cannot be divided with $t-1$ cuts~\cite{BNRSZ}. For groups of agents sharing a bundle,
see~\cite{SHS}.

\subsection{Universal splittings}
Theorem~\ref{thm:two} shows that for every valuation there are two fair bisections with at most
$k+1$ cuts which differ by a flip and at which the sign of $v(A)-v(B)$ changes. On the other hand,
Proposition~\ref{prop:counter} shows that one cannot always choose a \emph{single} flipping
sequence with this property for all valuations, and Question~\ref{q:k+2} asks whether $k+2$ cuts
always suffice for flipping sequences. For walks (Conjecture~\ref{conj:walks}) the answer seems to
be $k+1$. A continuous analogue explains why: the fair splittings of the continuous necklace with
$k+1$ cuts form, generically, a one-dimensional set on the configuration sphere, symmetric with
respect to the antipodal map, and a symmetric connected component of it, rounded to the beads, is
naturally a walk rather than a flipping sequence, since a moving cut may pass through a bead
several times.

\subsection{Algorithms}
Our proof of Theorem~\ref{thm:two} for $k\ge2$ relies on the Hobby--Rice theorem, and we do not
know the complexity of finding a fair EF1 bisection with $k+1$ cuts when $k$ is part of the input.
Since a fair bisection with $k$ cuts is PPA-hard to find~\cite{FRG}, while one extra cut is
allowed here, the question seems interesting. For one colour, Corollary~\ref{cor:k1} and the proof
of Theorem~\ref{thm:three} give polynomial algorithms.

\section*{Declaration of generative AI and AI-assisted technologies}
During the preparation of this work the authors used ChatGPT Astra Pro~6 (OpenAI) and Claude (Anthropic,
model Claude Opus~5.5). ChatGPT Astra helped with the proof of Theorem~\ref{thm:two-intro}. Claude
obtained the results for three and more thieves: Theorem~\ref{thm:three} with its proof in
Section~\ref{sec:more}, including the discrete Darboux property for arbitrary flipping sequences
(Lemma~\ref{lem:darboux}), and the results for four and more thieves mentioned in
Section~\ref{sec:concluding}. It also carried out the computer
experiments reported in the paper and helped to edit the manuscript and prepare the figures. The
authors reviewed and verified all of the content and take full responsibility for this publication.

\end{document}